\pdfoutput=1
\documentclass[11pt,reqno,tbtags]{amsart}
\usepackage[T1]{fontenc}
\usepackage{lmodern}
\usepackage{microtype}
\usepackage{amsmath,amssymb,amsthm,mathtools}
\usepackage{esint}
\usepackage{enumitem}
\usepackage{xcolor}
\usepackage[a4paper,margin=1in]{geometry}
\usepackage{hyperref}
\hypersetup{colorlinks=true, linkcolor=blue, citecolor=blue, urlcolor=blue}
\usepackage{cleveref}

\usepackage[backend=biber,style=numeric,sorting=nyt,giveninits=true]{biblatex}
\numberwithin{equation}{section}
\allowdisplaybreaks

\theoremstyle{plain}
\newtheorem{theorem}{Theorem}[section]
\newtheorem{lemma}[theorem]{Lemma}
\newtheorem{proposition}[theorem]{Proposition}

\theoremstyle{definition}
\newtheorem{definition}[theorem]{Definition}

\newcommand{\R}{\mathbb{R}}

\newcommand{\dd}{\mathrm{d}}
\newcommand{\dx}{\,\dd x}
\newcommand{\dy}{\,\dd y}
\newcommand{\dz}{\,\dd z}

\DeclareMathOperator{\supp}{supp}

\DeclareMathOperator{\dist}{dist}

\makeatletter
\AtBeginDocument{
  \def\strut@{\copy\strutbox@\vphantom{$\dfrac{1}{1}$}}
}
\renewenvironment{proof}[1][\proofname]{\par
  \pushQED{\qed}%
  \normalfont \topsep6\p@\@plus6\p@\relax
  \trivlist
  \item[\hskip\labelsep\bfseries #1\@addpunct{.}]\ignorespaces
}{%
  \popQED\endtrivlist\@endpefalse
}
\makeatother

\begin{document}

\title[Calder{\'o}n--Zygmund estimates for double phase equations]{Calder{\'o}n--Zygmund estimates for double phase equations with discontinuous modulating coefficients}

\author[W. Chang]{Wenrui Chang}
\address{Wenrui Chang \newline
School of Mathematics, Qilu Normal University, Jinan 250200, China}
\email{wenruichang@bjtu.edu.cn}


\begin{abstract}
We prove local Calder{\'o}n--Zygmund estimates for weak solutions to nonhomogeneous double phase equations governed by the density
$\varphi(x,t)\coloneqq t^p+a(x)t^q$ on $\Omega$, 
where $1<p\le q<\infty$ and the modulating coefficient $0\le a\in L^1_{\mathrm{loc}}(\Omega)$ may be discontinuous and unbounded.
We introduce a local $\log$-$\mathrm{BMO}$ condition on $\varphi(x,t)$ to control its logarithmic mean oscillation; if this oscillation is sufficiently small, we obtain local $L^\gamma$ estimates for every $\gamma>1$.
In particular, our result covers the case $a\in C^{0,\alpha}_{\mathrm{loc}}(\Omega)$ with $\frac{q}{p}\le1+\frac{\alpha}{n}$.
\end{abstract}

\maketitle

\section{Introduction}

Let $\Omega\subset\R^n$ ($n\ge2$) be a bounded domain. We consider the nonhomogeneous equation
\begin{equation}\label{eq:pde}
 -\operatorname{div}\mathcal{A}(x,Du)=-\operatorname{div}\mathcal{A}(x,F)
 \qquad\text{in }\Omega,
\end{equation}
where $\mathcal{A}:\Omega\times\R^n\to\R^n$ is given by
\begin{equation*}
 \mathcal{A}(x,z)\coloneqq p|z|^{p-2}z+a(x)q|z|^{q-2}z
 \qquad\text{for }z\in\R^n\setminus\{0\},
\end{equation*}
with $1 < p \le q < \infty$, $a :\Omega\to[0,\infty)$ is a measurable modulating coefficient with $a\in L^1_{\mathrm{loc}}(\Omega)$, $\mathcal{A}(x,0)\coloneqq0$, and $F:\Omega\to\R^n$ is a measurable vector field. The growth and ellipticity of 
$\mathcal{A}$ are governed by the double phase density
\begin{equation*}
\varphi(x,t)\coloneqq t^p+a(x) t^q
 \qquad\text{for }x\in\Omega\text{ and }t\ge0,
\end{equation*}

The Calder{\'o}n--Zygmund theory for elliptic equations with discontinuous coefficients has been extensively studied.
Thanks to the vanishing mean oscillation $\mathrm{VMO}$ functions introduced by Sarason~\cite{Sa75}, Di Fazio~\cite{Di96} proved $L^\gamma$ estimates for 
linear elliptic equations with $\mathrm{VMO}$ coefficients via singular integral methods, then 
Caffarelli and Peral~\cite{CaP98} also obtained the same results with small $\mathrm{BMO}$ seminorms of coefficients by Hardy--Littlewood maximal function techniques.
In the nonlinear setting, Kinnunen and Zhou~\cite{KiZ99} proved local Calder{\'o}n--Zygmund estimates for $p$-Laplace type equations with $\mathrm{VMO}$ coefficients, and Byun and Wang~\cite{ByW08} later established global estimates for nonlinear equations with small $\mathrm{BMO}$ coefficients in Reifenberg-flat domains.
In particular, Calder{\'o}n--Zygmund theory remains valid even for partially $\mathrm{VMO}$ (or partially small $\mathrm{BMO}$) coefficients, which are merely measurable in one spatial direction and have vanishing (or small) mean oscillation in the remaining directions. Kim and Krylov~\cite{KiK07} initiated this direction for nondivergence elliptic equations, Dong and Kim~\cite{DoK10} developed an $L^\gamma$ theory for divergence-form equations with partially $\mathrm{BMO}$ coefficients.

For degenerate elliptic equations, the regularity of solutions is closely related to the integrability and oscillation properties of the underlying weights. Fabes, Kenig and Serapioni~\cite{FaKS82} proved local H{\"o}lder continuity of weak solutions to linear degenerate elliptic equations associated with Muckenhoupt $A_2$ weights. Cao, Mengesha and Phan~\cite{CaMP18} established weighted gradient estimates under an additional smallness condition on the weighted mean oscillation of the coefficients.
More recently, Balci, Diening, Giova and Passarelli di Napoli~\cite{BaDGP22} obtained local Calder{\'o}n--Zygmund estimates for a class of degenerate elliptic equations of $p$-Laplacian type by imposing a small $\log$-$\mathrm{BMO}$ condition on the matrix-valued weight coefficients. Such a condition controls the relative oscillation of the weight and allows for both degeneracy and unboundedness.

The double phase functional
\begin{equation}\label{eq:fun}
u\mapsto\int_\Omega\varphi(x,|Du|)\dx
\end{equation} 
was introduced by Zhikov
~\cite{Zh86,Zh95} in connection with the study of strongly anisotropic materials and the Lavrentiev phenomenon.
Over the past several decades, double phase problems have attracted sustained interest. Esposito, Leonetti and Mingione~\cite{EsLM04} showed that if
\begin{equation}\label{eq:gap}
a\in C^{0,\alpha}_{\mathrm{loc}}(\Omega)
 \quad\text{with}\quad
 \frac{q}{p} < 1+\frac{\alpha}{n},
\end{equation}
then minimizers of~\eqref{eq:fun} achieve higher integrability from $W^{1,p}_{\mathrm{loc}}(\Omega)$ to $W^{1,q}_{\mathrm{loc}}(\Omega)$, 
and provided counterexamples confirming that condition~\eqref{eq:gap} is almost sharp.
Colombo and Mingione~\cite{CoM15} proved local $C^{1,\alpha}$ regularity of minimizers for \eqref{eq:fun} under condition \eqref{eq:gap}, and later 
Baroni, Colombo, and Mingione~\cite{BaCM18}
extended this result to the borderline case $\frac{q}{p} = 1+\frac{\alpha}{n}$. Meanwhile, Colombo and Mingione \cite{CoM16} also established local Calder{\'o}n--Zygmund estimates for~\eqref{eq:pde} under condition \eqref{eq:gap}, they showed that
\begin{equation*}
  \varphi(\cdot,|F|)
  \in L^\gamma_{\mathrm{loc}}(\Omega)
  \quad\Longrightarrow\quad
  \varphi(\cdot,|Du|)
  \in L^\gamma_{\mathrm{loc}}(\Omega)
\end{equation*}
for any $\gamma>1$. De Filippis and Mingione~\cite{DeM20} extended this result to the borderline case $\frac{q}{p}=1+\frac{\alpha}{n}$.

For double phase equations with discontinuous modulating coefficients, Adamadze, Diening, Kopaliani and Ok~\cite{AdDKO26} established local H\"older continuity of weak solutions to the homogeneous equation under a Muckenhoupt condition in the generalized Orlicz setting. For a double phase density defined on $\mathbb R^n$, this condition takes the form
\begin{equation*}
 [\varphi]_{\mathcal{A}}\coloneqq\sup_B\frac{\|\mathbf{1}_B\|_{L^\varphi(\R^n)}\|\mathbf{1}_B\|_{L^{\varphi^*}(\R^n)}}{|B|}<\infty,
\end{equation*}
where $\varphi^*(x,t)\coloneqq\sup_{s\ge0}\{st-\varphi(x,s)\}$ is the complementary function of $\varphi(x,t)$.
Motivated by their results, we study local Calder{\'o}n--Zygmund estimates for~\eqref{eq:pde} when the modulating coefficient $a(x)$ is allowed to be discontinuous and unbounded. Since $a(x)$ may vanish on a set of positive measure, a logarithmic mean oscillation condition on $a(x)$ itself would exclude some basic double phase models. For every $t>0$, however, the density $\varphi(x,t)$ is strictly positive and
\begin{equation*}
 \log\varphi(x,t)
 =p\log t+\log\bigl(1+a(x)t^{q-p}\bigr).
\end{equation*}
We therefore impose a local smallness condition on the mean oscillation of $\log\varphi(\cdot,t)$ for values of $t$ determined by the energy on the ball.

\begin{definition}
For $\delta,R>0$, we say that $\varphi$ satisfies the $(\delta,R)$-$\log$-$\mathrm{BMO}$ condition on $\Omega$ if for every ball $B_\rho\Subset\Omega$ with $\rho\le R$ and any $t>0$ satisfying
\begin{equation*}
 \int_{B_\rho}\varphi(x,t)\dx\le1,
\end{equation*}
it holds that
\begin{equation}\label{eq:bmo}
 \fint_{B_\rho}\bigl|\log\varphi(x,t)-\langle\log\varphi(\cdot,t)\rangle_{B_\rho}\bigr|\dx\le\delta.
\end{equation}
\end{definition}

We note that if $a\in C^{0,\alpha}_{\mathrm{loc}}(\Omega)$ and $\frac{q}{p} < 1+\frac{\alpha}{n}$, then for every subdomain $\Omega'\Subset\Omega$ and any $\delta>0$, there exists $R\in(0,1]$ such that $\varphi(x, t) = t^p + a(x) t^q$ satisfies the $(\delta,R)$-$\log$-$\mathrm{BMO}$ condition on $\Omega'$. In fact, for any ball $B_\rho\subset\Omega'$ with $\rho\le1$ and $t>0$ satisfying $\int_{B_\rho}\varphi(x,t)\dx\le1$, we have $|B_\rho|t^p\le1$, which yields $t\le\omega_n^{{-1}/{p}}\rho^{-{n}/{p}}$, where $\omega_n$ denotes the measure of the unit ball in $\R^n$. Then for all $x,y\in B_\rho$, it follows that
\begin{equation*}
 \begin{aligned}[b]
  \frac{\varphi(x,t)}{\varphi(y,t)}
  ={}&1+\frac{\bigl(a(x)-a(y)\bigr)t^q}{t^p+a(y)t^q}\\
  \le{}&1+\frac{\bigl|a(x)-a(y)\bigr|t^q}{t^p}\\
  \le{}&1+[a]_{C^{0,\alpha}(\Omega')}|x-y|^\alpha t^{q-p}\\
  \le{}&1+2^\alpha\omega_n^{-\frac{q-p}{p}}[a]_{C^{0,\alpha}(\Omega')}\rho^{\alpha-\frac{n(q-p)}{p}}.
 \end{aligned}
\end{equation*}
Taking logarithms and exchanging $x$ and $y$ yields
\begin{equation}\label{eq:osc}
 \sup_{x,y\in B_\rho}\bigl|\log\varphi(x,t)-\log\varphi(y,t)\bigr|
 \le2^\alpha\omega_n^{-\frac{q-p}{p}}[a]_{C^{0,\alpha}(\Omega')}\rho^{\alpha-\frac{n(q-p)}{p}}.
\end{equation}
Since $\alpha-\frac{n(q-p)}{p}>0$ under~\eqref{eq:gap}, for any $\delta>0$, we can choose $R\in(0,1]$ sufficiently small such that $\varphi$ satisfies the $(\delta,R)$-$\log$-$\mathrm{BMO}$ condition on $\Omega'$. However, this fails in the borderline case $a\in C^{0,\alpha}_{\mathrm{loc}}(\Omega)$ with $\frac{q}{p}=1+\frac{\alpha}{n}$, since the right-hand side of~\eqref{eq:osc} is independent of $\rho$ if $\alpha-\frac{n(q-p)}{p}=0$. To overcome this difficulty, we introduce a refined version as follows.

\begin{definition}\label{def:bmo}
For $\delta,\tau,R>0$, we say that $\varphi$ satisfies the $(\delta,\tau,R)$-$\log$-$\mathrm{BMO}$ condition on $\Omega$ if for every ball $B_\rho\Subset\Omega$ with $\rho\le R$ and any $t>0$ satisfying
\begin{equation}\label{eq:tau}
 \int_{B_\rho}\varphi(x,t)\dx\le\tau,
\end{equation}
the oscillation estimate \eqref{eq:bmo} holds.
\end{definition}

The refined bound ~\eqref{eq:tau} implies $t\le\bigl(\frac{\tau}{\omega_n}\bigr)^{\frac{1}{p}}\rho^{-\frac{n}{p}}$, and the same arguments as in~\eqref{eq:osc} give
\begin{equation*}
 \sup_{x,y\in B_\rho}\bigl|\log\varphi(x,t)-\log\varphi(y,t)\bigr|
 \le2^\alpha\Bigl(\frac{\tau}{\omega_n}\Bigr)^{\frac{q-p}{p}}[a]_{C^{0,\alpha}(\Omega')}\rho^{\alpha-\frac{n(q-p)}{p}}.
\end{equation*}
Thus, for $a\in C^{0,\alpha}_{\mathrm{loc}}(\Omega)$ with $\frac{q}{p}\le1+\frac{\alpha}{n}$, every subdomain $\Omega'\Subset\Omega$ and any $\delta>0$, we can choose $\tau,R\in(0,1]$ sufficiently small so that $\varphi$ satisfies the $(\delta,\tau,R)$-$\log$-$\mathrm{BMO}$ condition on $\Omega'$.

Now we recall the definition of weak solutions to~\eqref{eq:pde}.

\begin{definition}
Let $F:\Omega\to\R^n$ be measurable with $\varphi(\cdot,|F|)\in L^1_{\mathrm{loc}}(\Omega)$. A function $u\in W^{1,1}_{\mathrm{loc}}(\Omega)$ with $\varphi(\cdot,|Du|)\in L^1_{\mathrm{loc}}(\Omega)$ is called a weak solution to~\eqref{eq:pde} if for every $\psi\in C^\infty_0(\Omega)$ it holds that
\begin{equation}\label{eq:weak}
 \int_\Omega\langle\mathcal{A}(x,Du),D\psi\rangle\dx
 =\int_\Omega\langle\mathcal{A}(x,F),D\psi\rangle\dx.
\end{equation}
\end{definition}

Our main result is the following theorem.

\begin{theorem}\label{thm:main}
Let $1<p\le q<\infty$ and let $u\in W^{1,1}_{\mathrm{loc}}(\Omega)$ with $\varphi(\cdot,|Du|)\in L^1_{\mathrm{loc}}(\Omega)$ be a weak solution to~\eqref{eq:pde}. For any $\gamma\in(1,\infty)$, there exists $\delta=\delta(n,p,q,\gamma)\in(0,1)$ such that if $\varphi$ satisfies the $(\delta,\tau,R)$-$\log$-$\mathrm{BMO}$ condition on $\Omega$ \textup{(}Definition~\ref{def:bmo}\textup{)} for some $\tau,R\in(0,1]$ and $\varphi(\cdot,|F|)\in L^\gamma_{\mathrm{loc}}(\Omega)$, then $\varphi(\cdot,|Du|)\in L^\gamma_{\mathrm{loc}}(\Omega)$. Moreover, there exists a constant $c=c\,(n,p,q,\gamma)>0$ such that for every ball $B_{2r}(x_0)\Subset\Omega$ with $2r\le R$ and $\int_{B_{2r}(x_0)}\varphi(x,|Du|)\dx\le\tau$, we have
\begin{equation}\label{eq:cz}
 \biggl(\fint_{B_r(x_0)}\varphi(x,|Du|)^\gamma\dx\biggr)^{\frac{1}{\gamma}}
 \le c\fint_{B_{2r}(x_0)}\varphi(x,|Du|)\dx
  +c\,\biggl(\fint_{B_{2r}(x_0)}\varphi(x,|F|)^\gamma\dx\biggr)^{\frac{1}{\gamma}}.
\end{equation}
\end{theorem}

We briefly outline the main difficulties and proof strategy.
In the classical comparison argument for double phase problems, freezing the modulating coefficient at its infimum that $\varphi^{-}_{B}(t) = t^p + \inf_{x\in B} a(x)t^q$. It ensures that $\varphi^{-}_{B}(|Du|) \in L^1(B)$ and then $u$ can be used as a boundary datum for the autonomous problem, so that $u-v$ is an admissible test function for deriving comparison estimates. 
However, under our $\log$-$\mathrm{BMO}$ condition, the frozen autonomous problem must be defined using the integral average of $a(x)$ that $\varphi_{B}(t) = t^p + a_B t^q$ with $a_B = \fint_B a(x)\dx$. In this setting, it is unclear whether $\varphi_{B}(|Du|) \in L^1(B)$.
To overcome this obstruction, we mollify $u$ to obtain a smooth function $u_\eta$ and prescribe $u_\eta$ as the boundary datum for the averaged autonomous problem. By transferring the perturbation through the intermediate approximation $u_\eta$ between $u$ and $v$, we establish the required comparison estimate, and then we complete the proof via the exit-time covering argument and the good-$\lambda$ technique.

We restrict our attention to the model equation~\eqref{eq:pde}, but the same argument applies to more general equations with double phase growth. Moreover, since we treat $\varphi(x,t)$ as a whole almost throughout the analysis, the result in this paper is naturally expected to extend to generalized Orlicz growth problems as in~\cite{HaH19,HaO22}.

\section{Preliminaries}

In this section, we collect notation and derive some preliminary estimates that will be used. 
Throughout the paper, $c$ denotes a positive constant that may vary from line to line, with relevant dependencies indicated in parentheses.
We denote by $B_r(x_0)$ the open ball of radius $r>0$ centered at $x_0\in\R^n$, and by $\omega_n\coloneqq|B_1|$ the measure of the unit ball. 
For $f\in L^1(B)$, we denote its integral average over a ball $B$ by 
$$\langle f\rangle_B\coloneqq\fint_B f\dx = \frac{1}{|B|}\int_B f\dx.$$ 
For each ball $B\Subset\Omega$, since $0\le a\in L^1(B)$, we denote 
\begin{equation*}
 \varphi_B(t)\coloneqq\fint_B\varphi(x,t)\dx=t^p+a_B t^q
 \qquad\text{with}\qquad
a_B\coloneqq\fint_B a(x)\dx.
\end{equation*}
For all $x\in\Omega$, $t\ge0$ and $\sigma\ge0$, it is clear that
\begin{equation}\label{eq:d2}
 \min\{\sigma^p,\sigma^q\}\varphi(x,t)\le\varphi(x,\sigma t)\le\max\{\sigma^p,\sigma^q\}\varphi(x,t).
\end{equation}
We write $\varphi'(x,t)\coloneqq\partial_t\varphi(x,t)$ and $\varphi''(x,t)\coloneqq\partial_{tt}\varphi(x,t)$, and then
\begin{equation*}
 p-1\le\frac{t\varphi''(x,t)}{\varphi'(x,t)}\le q-1
 \qquad\text{for all }x\in\Omega\text{ and }t>0.
\end{equation*}

In the following, we present a John--Nirenberg type lemma for $\varphi(x,t)$. The prototype can be found in \cite[Propositions~2.3 and~2.4]{BaDGP22}.

\begin{lemma}\label{lem:jn}
Let $\varphi$ satisfy the $(\delta,\tau,R)$-$\log$-$\mathrm{BMO}$ condition on $\Omega$ for some $\delta,\tau,R>0$. For every $m\in[1,\infty)$, there exists $\delta_1=\delta_1(n,m)\in(0,1)$ such that if $\delta\le\delta_1$, then for every ball $B_\rho\Subset\Omega$ with $\rho\le R$ and any $t>0$ satisfying $\int_{B_\rho}\varphi(x,t)\dx\le\tau$, we have
\begin{equation}\label{eq:jn-r}
 \fint_{B_\rho}\Bigl(\frac{\varphi(x,t)}{\varphi_{B_\rho}(t)}\Bigr)^m\dx\le2,
 \qquad
 \fint_{B_\rho}\Bigl(\frac{\varphi_{B_\rho}(t)}{\varphi(x,t)}\Bigr)^m\dx\le2,
\end{equation}
and
\begin{equation}\label{eq:jn-d}
 \biggl(\fint_{B_\rho}\Bigl|\frac{\varphi(x,t)-\varphi_{B_\rho}(t)}{\varphi_{B_\rho}(t)}\Bigr|^m\dx\biggr)^{\frac{1}{m}}
 \le c\,\delta,
\end{equation}
where $c=c\,(n,m)>0$.
\end{lemma}

\begin{proof}
For every subball $B'=B_s(y)\subset B_\rho$, we have $s\le\rho\le R$ and $\int_{B'}\varphi(x,t)\dx\le\int_{B_\rho}\varphi(x,t)\dx\le\tau$. Applying Definition~\ref{def:bmo} on $B'\subset B_\rho$ gives
\begin{equation*}
 \sup_{B'\subset B_\rho}\fint_{B'}\bigl|\log\varphi(x,t)-\langle\log\varphi(\cdot,t)\rangle_{B'}\bigr|\dx\le\delta.
\end{equation*}
If the left-hand side is zero, then $\varphi(x,t)=\varphi_{B_\rho}(t)$ almost everywhere in $B_\rho$ and~\eqref{eq:jn-r}--\eqref{eq:jn-d} hold trivially. Otherwise, by the John--Nirenberg inequality~\cite[Theorem~2.11]{Gi03} (which equally applies to balls, since balls and cubes are mutually contained up to a dimensional scaling), there exist constants $c_1=c_1(n)>0$ and $c_2=c_2(n)>0$ such that for
\begin{equation*}
 \varPsi(x)\coloneqq\log\varphi(x,t)-\langle\log\varphi(\cdot,t)\rangle_{B_\rho},
\end{equation*}
we have
\begin{equation}\label{eq:jn-t}
 \bigl|\{x\in B_\rho:|\varPsi(x)|>\lambda\}\bigr|\le c_1\exp\Bigl(-\frac{c_2\lambda}{\delta}\Bigr)|B_\rho|
 \qquad\text{for all }\lambda>0.
\end{equation}

We now choose
\begin{equation*}
 \delta_1\coloneqq\min\biggl\{\frac{1}{2},\,\frac{c_2}{2m},\,\frac{c_2}{12m^2 c_1^{\frac{1}{m}}}\biggr\}\in(0,1).
\end{equation*}
For $\delta\le\delta_1$, we have
\begin{equation}\label{eq:jn-g}
 m - \frac{c_2}{\delta}\le -\frac{c_2}{2\delta}.
\end{equation}
Using $e^\lambda-1\le\lambda e^\lambda$ for $\lambda\ge0$, we obtain
\begin{equation}\label{eq:exp-d}
 \frac{\dd}{\dd\lambda}(e^\lambda-1)^m=m(e^\lambda-1)^{m-1}e^\lambda\le m\lambda^{m-1}e^{m\lambda}.
\end{equation}
By Fubini's theorem,~\eqref{eq:jn-t},~\eqref{eq:jn-g}, and~\eqref{eq:exp-d}, we have
\begin{equation*}
 \begin{aligned}[b]
  &\fint_{B_\rho}\bigl(e^{|\varPsi(x)|}-1\bigr)^m\dx\\
  ={}&\int_0^\infty m(e^\lambda-1)^{m-1}e^\lambda\frac{|\{x\in B_\rho:|\varPsi(x)|>\lambda\}|}{|B_\rho|}\,\dd\lambda\\
  \le{}&c_1 m\int_0^\infty\lambda^{m-1}\exp\biggl(\Bigl(m-\frac{c_2}{\delta}\Bigr)\lambda\biggr)\,\dd\lambda\\
  \le{}&c_1 m\int_0^\infty\lambda^{m-1}\exp\Bigl(-\frac{c_2\lambda}{2\delta}\Bigr)\,\dd\lambda.
 \end{aligned}
\end{equation*}
Moreover, using $\xi\le e^\xi$ for $\xi=\frac{c_2\lambda}{4m\delta}$ and $\frac{m-1}{m}<1$, it follows that
\begin{equation*}
 \begin{aligned}[b]
  \lambda^{m-1}
  ={}&\Bigl(\frac{4m\delta}{c_2}\Bigr)^{m-1}\Bigl(\frac{c_2\lambda}{4m\delta}\Bigr)^{m-1}\\
  \le{}&\Bigl(\frac{4m\delta}{c_2}\Bigr)^{m-1}\exp\Bigl(\frac{(m-1)c_2\lambda}{4m\delta}\Bigr)\\
  \le{}&\Bigl(\frac{4m\delta}{c_2}\Bigr)^{m-1}\exp\Bigl(\frac{c_2\lambda}{4\delta}\Bigr),
 \end{aligned}
\end{equation*}
and hence
\begin{equation*}
 \begin{aligned}[b]
  &\fint_{B_\rho}\bigl(e^{|\varPsi(x)|}-1\bigr)^m\dx\\
  \le{}&c_1 m\Bigl(\frac{4m\delta}{c_2}\Bigr)^{m-1}\int_0^\infty\exp\Bigl(-\frac{c_2\lambda}{4\delta}\Bigr)\,\dd\lambda\\
  ={}&c_1\Bigl(\frac{4m\delta}{c_2}\Bigr)^m.
 \end{aligned}
\end{equation*}
Since $\delta\le\frac{c_2}{12m^2 c_1^{\frac{1}{m}}}$, we have
\begin{equation}\label{eq:exp-x}
 \biggl(\fint_{B_\rho}\bigl(e^{|\varPsi(x)|}-1\bigr)^m\dx\biggr)^{\frac{1}{m}}
 \le\frac{4m c_1^{\frac{1}{m}}}{c_2}\delta
 \le\frac{1}{3m},
\end{equation}
and by Minkowski's inequality together with $1 + \xi \le e^{\xi}$ for $\xi \in \mathbb{R}$, it holds that
\begin{equation}\label{eq:exp-i}
 \fint_{B_\rho} e^{m|\varPsi(x)|}\dx
 \le\Bigl(1+\frac{1}{3m}\Bigr)^m
 \le e^{\frac{1}{3}}.
\end{equation}

It is clear that $\varphi(x,t)=e^{\langle\log\varphi(\cdot,t)\rangle_{B_\rho}}e^{\varPsi(x)}$ and $\varphi_{B_\rho}(t)=\fint_{B_\rho}\varphi(x,t)\dx=e^{\langle\log\varphi(\cdot,t)\rangle_{B_\rho}}\langle e^{\varPsi}\rangle_{B_\rho}$. Since $\langle\varPsi\rangle_{B_\rho}=0$, Jensen's inequality gives $\langle e^{\varPsi}\rangle_{B_\rho}\ge e^{\langle\varPsi\rangle_{B_\rho}}=1$. Thus by~\eqref{eq:exp-i} we obtain
\begin{equation*}
 \fint_{B_\rho}\Bigl(\frac{\varphi(x,t)}{\varphi_{B_\rho}(t)}\Bigr)^m\dx
 =\fint_{B_\rho}\Bigl(\frac{e^{\varPsi(x)}}{\langle e^{\varPsi}\rangle_{B_\rho}}\Bigr)^m\dx
 \le\fint_{B_\rho} e^{m|\varPsi(x)|}\dx
 \le e^{\frac{1}{3}}
 <2,
\end{equation*}
and
\begin{equation*}
 \begin{aligned}[b]
  \fint_{B_\rho}\Bigl(\frac{\varphi_{B_\rho}(t)}{\varphi(x,t)}\Bigr)^m\dx
  ={}&\fint_{B_\rho}\Bigl(\frac{\langle e^{\varPsi}\rangle_{B_\rho}}{e^{\varPsi(x)}}\Bigr)^m\dx
   \le\langle e^{|\varPsi|}\rangle_{B_\rho}^m\fint_{B_\rho} e^{m|\varPsi(x)|}\dx\\
  \le{}&\biggl(\fint_{B_\rho} e^{m|\varPsi(x)|}\dx\biggr)^2
   \le e^{\frac{2}{3}}
   <2,
 \end{aligned}
\end{equation*}
which proves~\eqref{eq:jn-r}. Moreover, by $\langle e^{\varPsi}\rangle_{B_\rho}\ge1$ and $|e^{\varPsi}-1|\le e^{|\varPsi|}-1$, we have
\begin{equation*}
 \begin{aligned}[b]
  \Bigl|\frac{\varphi(x,t)-\varphi_{B_\rho}(t)}{\varphi_{B_\rho}(t)}\Bigr|
  ={}&\Bigl|\frac{e^{\varPsi(x)}-\langle e^{\varPsi}\rangle_{B_\rho}}{\langle e^{\varPsi}\rangle_{B_\rho}}\Bigr|
  \le\bigl|e^{\varPsi(x)}-\langle e^{\varPsi}\rangle_{B_\rho}\bigr|\\
  \le{}&\bigl(e^{|\varPsi(x)|}-1\bigr)+\fint_{B_\rho}\bigl(e^{|\varPsi(y)|}-1\bigr)\dy,
 \end{aligned}
\end{equation*}
so Minkowski's inequality, H{\"o}lder's inequality, and~\eqref{eq:exp-x} yield
\begin{equation*}
 \biggl(\fint_{B_\rho}\Bigl|\frac{\varphi(x,t)-\varphi_{B_\rho}(t)}{\varphi_{B_\rho}(t)}\Bigr|^m\dx\biggr)^{\frac{1}{m}}
 \le2\biggl(\fint_{B_\rho}\bigl|e^{|\varPsi(x)|}-1\bigr|^m\dx\biggr)^{\frac{1}{m}}
 \le\frac{8m c_1^{\frac{1}{m}}}{c_2}\delta,
\end{equation*}
which proves~\eqref{eq:jn-d}.
\end{proof}

The following lemma is a generalized Jensen's inequality for $\varphi(x,t)$.

\begin{lemma}\label{lem:jen}
There exists $\delta_2=\delta_2(n,p,q)\in(0,1)$ such that if $\varphi$ satisfies the $(\delta,\tau,R)$-$\log$-$\mathrm{BMO}$ condition on $\Omega$ with $\delta\le\delta_2$ and $\tau,R\in(0,1]$, then for every ball $B_\rho\Subset\Omega$ with $\rho\le R$ and any $f\in L^1(B_\rho)$ satisfying
\begin{equation}\label{eq:j-hyp}
 \int_{B_\rho}\varphi\bigl(x,|f(x)|\bigr)\dx\le\tau,
\end{equation}
we have
\begin{equation}\label{eq:jen}
 \fint_{B_\rho}\varphi\bigl(x,\langle|f(x)|\rangle_{B_\rho}\bigr)\dx
 \le2^q\fint_{B_\rho}\varphi\bigl(x,|f(x)|\bigr)\dx.
\end{equation}
\end{lemma}

\begin{proof}
In this proof, we may assume $\fint_{B_\rho}\varphi\bigl(x,|f(x)|\bigr)\dx>0$, otherwise $f=0$ a.e.\ in $B_\rho$ and~\eqref{eq:jen} holds trivially. 
We write 
\begin{equation*}
t_0 := \varphi_{B_\rho}^{-1}\biggl(\fint_{B_\rho}\varphi\bigl(x,|f(x)|\bigr)\dx\biggr).
\end{equation*}
It is clear that $t_0>0$ and using \eqref{eq:j-hyp} we get
\begin{equation*}
\begin{aligned}[b]
   \int_{B_\rho}\varphi(x,t_0)\dx
   ={}& |B_\rho|\,\Bigl(t_0^p+a_{B_\rho}t_0^q\Bigr)
   = |B_\rho|\,\varphi_{B_\rho}(t_0)\\
   ={}& \int_{B_\rho}\varphi\bigl(x,|f(x)|\bigr)\dx
   \le\tau.
\end{aligned}
\end{equation*}
Let $\delta_2\coloneqq\delta_1(n,m)$ in Lemma~\ref{lem:jn} with $m\coloneqq\max\bigl\{1,\frac{1}{p-1}\bigr\}$. Then by~\eqref{eq:jn-r} in Lemma~\ref{lem:jn}, for $\delta\le\delta_2$ we have
\begin{equation}\label{eq:j-rat}
 \fint_{B_\rho}\Bigl(\frac{\varphi_{B_\rho}(t_0)}{\varphi(x,t_0)}\Bigr)^{\frac{1}{p-1}}\dx\le2.
\end{equation}
It follows from H{\"o}lder's inequality and \eqref{eq:j-rat} that
\begin{equation}\label{eq:j-hol}
 \begin{aligned}[b]
  \frac{\langle|f|\rangle_{B_\rho}}{t_0}
  ={}&\fint_{B_\rho}\frac{|f(x)|}{t_0}\Bigl(\frac{\varphi(x,t_0)}{\varphi_{B_\rho}(t_0)}\Bigr)^{\frac{1}{p}}\Bigl(\frac{\varphi_{B_\rho}(t_0)}{\varphi(x,t_0)}\Bigr)^{\frac{1}{p}}\dx\\
  \le{}&\biggl(\fint_{B_\rho}\Bigl(\frac{|f(x)|}{t_0}\Bigr)^p\frac{\varphi(x,t_0)}{\varphi_{B_\rho}(t_0)}\dx\biggr)^{\frac{1}{p}}\biggl(\fint_{B_\rho}\Bigl(\frac{\varphi_{B_\rho}(t_0)}{\varphi(x,t_0)}\Bigr)^{\frac{1}{p-1}}\dx\biggr)^{\frac{p-1}{p}}\\
  \le{}&\biggl(\fint_{B_\rho}\Bigl(\frac{|f(x)|}{t_0}\Bigr)^p\frac{\varphi(x,t_0)}{\varphi_{B_\rho}(t_0)}\dx\biggr)^{\frac{1}{p}}2^{\frac{p-1}{p}}.
 \end{aligned}
\end{equation}
A direct calculation gives
\begin{equation*}
 \begin{aligned}[b]
  \Bigl(\frac{|f(x)|}{t_0}\Bigr)^p\varphi(x,t_0)
  ={}&|f(x)|^p+\Bigl(\frac{|f(x)|}{t_0}\Bigr)^pa(x)\,t_0^q\\
  \le{}&|f(x)|^p+\biggl(1+\Bigl(\frac{|f(x)|}{t_0}\Bigr)^q\biggr)\,a(x)\,t_0^q\\
  ={}&\varphi\bigl(x,|f(x)|\bigr)+a(x)t_0^q\\
   \le{}&\varphi\bigl(x,|f(x)|\bigr)+\varphi(x,t_0),
 \end{aligned}
\end{equation*}
then by the definition of $t_0$ we have
\begin{equation*}
\begin{aligned}[b]
   \fint_{B_\rho}\Bigl(\frac{|f(x)|}{t_0}\Bigr)^p\frac{\varphi(x,t_0)}{\varphi_{B_\rho}(t_0)}\dx
   \le{}&\frac{1}{\varphi_{B_\rho}(t_0)}\fint_{B_\rho}\varphi\bigl(x,|f(x)|\bigr)\dx+\frac{1}{\varphi_{B_\rho}(t_0)}\fint_{B_\rho}\varphi(x,t_0)\dx\\
   ={}&1+1=2.
\end{aligned}
\end{equation*}
Substituting this estimate into~\eqref{eq:j-hol}, we obtain $\frac{\langle|f|\rangle_{B_\rho}}{t_0}\le2^{\frac{1}{p}}\cdot2^{\frac{p-1}{p}}=2$, that is, $\langle|f|\rangle_{B_\rho}\le2t_0$. Therefore,~\eqref{eq:d2} gives
\begin{equation*}
 \fint_{B_\rho}\varphi\bigl(x,\langle|f|\rangle_{B_\rho}\bigr)\dx
 \le \varphi_{B_\rho}(2t_0)
 \le 2^q\fint_{B_\rho}\varphi\bigl(x,|f(x)|\bigr)\dx,
\end{equation*}
which proves~\eqref{eq:jen}.
\end{proof}

As a consequence of Lemma~\ref{lem:jen}, we obtain the following smooth approximation result.

\begin{lemma}\label{lem:moll}
Let $\varphi$ satisfy the $(\delta,\tau,R)$-$\log$-$\mathrm{BMO}$ condition on $\Omega$ with $\delta\le\delta_2(n,p,q)$ and $\tau,R\in(0,1]$. For every $f\in W^{1,1}_0(\Omega)$ with $\varphi(\cdot,|Df|)\in L^1(\Omega)$ and any open subset $\Omega'$ with $\supp f\Subset\Omega'\Subset\Omega$, there exists a sequence $\{f_j\}_{j=1}^\infty\subset C^\infty_0(\Omega')$ such that
\begin{equation*}
 \lim_{j\to\infty}\int_\Omega\varphi\bigl(x,|Df_j-Df|\bigr)\dx=0.
\end{equation*}
\end{lemma}

\begin{proof}
We write \begin{equation*}
 d_0\coloneqq\frac{1}{3}\min\Bigl\{R,\,\dist(\supp f,\partial\Omega'),\,\dist(\Omega',\partial\Omega)\Bigr\}>0.
\end{equation*}
Let $\zeta\in C^\infty_0\bigl(B_1(0)\bigr)$ denote a standard nonnegative radially symmetric mollifier with $\int_{\R^n}\zeta\dx=1$, and $\zeta_\varepsilon(x)\coloneqq\varepsilon^{-n}\zeta\Bigl(\frac{x}{\varepsilon}\Bigr)$ for $\varepsilon\in(0,d_0)$. We extend $f\equiv0$ outside $\Omega$, and write $f_\varepsilon\coloneqq\zeta_\varepsilon*f\in C^\infty_0(\Omega')$, so that $Df_\varepsilon=\zeta_\varepsilon*Df$ and both $Df_\varepsilon$ and $Df$ vanish outside $\Omega'$. Since $\int_\Omega\varphi\bigl(x,|Df(x)|\bigr)\dx<\infty$, we may fix $M>0$ large enough that
\begin{equation*}
 \int_{\{|Df|>M\}}\varphi\bigl(x,|Df(x)|\bigr)\dx\le\tau.
\end{equation*}
In what follows, we denote by $\mathbf{1}_{\mathcal{D}}$ the characteristic function of a set $\mathcal{D}$. Splitting $Df=Df\,\mathbf{1}_{\{|Df|\le M\}}+Df\,\mathbf{1}_{\{|Df|>M\}}$, we have
\begin{equation*}
 \begin{aligned}[b]
  |Df_\varepsilon(x)-Df(x)|
  \le{}&\bigl|\bigl(\zeta_\varepsilon*(Df\,\mathbf{1}_{\{|Df|\le M\}})\bigr)(x)-Df(x)\,\mathbf{1}_{\{|Df|\le M\}}(x)\bigr|\\
  &+\bigl|\bigl(\zeta_\varepsilon*(Df\,\mathbf{1}_{\{|Df|>M\}})\bigr)(x)\bigr|+|Df(x)|\,\mathbf{1}_{\{|Df|>M\}}(x).
 \end{aligned}
\end{equation*}
By the convexity of $\varphi(x,\cdot)$ and~\eqref{eq:d2}, it follows that
\begin{equation}\label{eq:m-spl}
 \begin{aligned}[b]
  &\int_\Omega\varphi\bigl(x,|Df_\varepsilon(x)-Df(x)|\bigr)\dx\\
  \le{}&3^{q-1}\int_{\Omega'}\varphi\Bigl(x,\bigl|\bigl(\zeta_\varepsilon*(Df\,\mathbf{1}_{\{|Df|\le M\}})\bigr)(x)-Df(x)\,\mathbf{1}_{\{|Df|\le M\}}(x)\bigr|\Bigr)\dx\\
  &+3^{q-1}\int_{\Omega'}\varphi\Bigl(x,\bigl|\bigl(\zeta_\varepsilon*(Df\,\mathbf{1}_{\{|Df|>M\}})\bigr)(x)\bigr|\Bigr)\dx\\
  &+3^{q-1}\int_{\{|Df|>M\}}\varphi\bigl(x,|Df(x)|\bigr)\dx.
 \end{aligned}
\end{equation}

For the first term on the right-hand side of~\eqref{eq:m-spl}, since $Df\,\mathbf{1}_{\{|Df|\le M\}}\in L^1(\Omega';\R^n)$, the standard properties of mollification yield
\begin{equation*}
 \bigl(\zeta_\varepsilon*(Df\,\mathbf{1}_{\{|Df|\le M\}})\bigr)(x)\to Df(x)\,\mathbf{1}_{\{|Df|\le M\}}(x)
 \qquad\text{a.e.\ in }\Omega'\text{ as }\varepsilon\to0.
\end{equation*}
Meanwhile, we see that $
 \bigl|\bigl(\zeta_\varepsilon*(Df\,\mathbf{1}_{\{|Df|\le M\}})\bigr)(x)-Df(x)\,\mathbf{1}_{\{|Df|\le M\}}(x)\bigr|\le2M$ and $a\in L^1_{\mathrm{loc}}(\Omega)$. By the dominated convergence theorem, we obtain
\begin{equation}\label{eq:m-sm}
 \lim_{\varepsilon\to0}\int_{\Omega'}\varphi\Bigl(x,\bigl|\bigl(\zeta_\varepsilon*(Df\,\mathbf{1}_{\{|Df|\le M\}})\bigr)(x)-Df(x)\,\mathbf{1}_{\{|Df|\le M\}}(x)\bigr|\Bigr)\dx=0.
\end{equation}

To estimate the second term on the right-hand side of~\eqref{eq:m-spl}, for any $x\in\Omega'$ and $z\in B_\varepsilon(x)$, we have $B_\varepsilon(x)\subset B_{2\varepsilon}(z)\Subset\Omega$, and hence
\begin{equation*}
 \begin{aligned}[b]
  &\bigl|\bigl(\zeta_\varepsilon*(Df\,\mathbf{1}_{\{|Df|>M\}})\bigr)(x)\bigr|\\
  ={}&\Bigl|\int_{\R^n}\zeta_\varepsilon(x-y)Df(y)\,\mathbf{1}_{\{|Df|>M\}}(y)\dy\Bigr|\\
  \le{}&\int_{B_\varepsilon(x)}\zeta_\varepsilon(x-y)|Df(y)|\,\mathbf{1}_{\{|Df|>M\}}(y)\dy\\
  \le{}&\|\zeta\|_{L^\infty(B_1)}\,\varepsilon^{-n}\int_{B_\varepsilon(x)}|Df(y)|\,\mathbf{1}_{\{|Df|>M\}}(y)\dy\\
  \le{}&c\,\bigl\langle|Df|\,\mathbf{1}_{\{|Df|>M\}}\bigr\rangle_{B_{2\varepsilon}(z)}.
 \end{aligned}
\end{equation*}
Since $\varepsilon<d_0\le\frac{1}{3}\dist(\supp f,\partial\Omega')$, we have $B_\varepsilon(x)\subset\Omega'$. With the above estimate and~\eqref{eq:d2} in hand, it follows from Fubini's theorem that
\begin{equation}\label{eq:m-fub}
 \begin{aligned}[b]
  &\int_{\Omega'}\varphi\Bigl(x,\bigl|\bigl(\zeta_\varepsilon*(Df\,\mathbf{1}_{\{|Df|>M\}})\bigr)(x)\bigr|\Bigr)\dx\\
  ={}&\int_{\Omega'}\fint_{B_\varepsilon(x)}\mathbf{1}_{\Omega'}(z)\,\varphi\Bigl(x,\bigl|\bigl(\zeta_\varepsilon*(Df\,\mathbf{1}_{\{|Df|>M\}})\bigr)(x)\bigr|\Bigr)\dz\dx\\
  \le{}&c\int_{\Omega'}\fint_{B_\varepsilon(x)}\mathbf{1}_{\Omega'}(z)\,\varphi\Bigl(x,\bigl\langle|Df|\,\mathbf{1}_{\{|Df|>M\}}\bigr\rangle_{B_{2\varepsilon}(z)}\Bigr)\dz\dx\\
  \le{}&c\int_{\Omega'}\fint_{B_{2\varepsilon}(z)}\varphi\Bigl(x,\bigl\langle|Df|\,\mathbf{1}_{\{|Df|>M\}}\bigr\rangle_{B_{2\varepsilon}(z)}\Bigr)\dx\dz.
 \end{aligned}
\end{equation}
Furthermore, it is clear that $2\varepsilon<R$ and $\int_{B_{2\varepsilon}(z)}\varphi\bigl(x,|Df|\,\mathbf{1}_{\{|Df|>M\}}\bigr)\dx\le\tau$. Applying Lemma~\ref{lem:jen} on $B_{2\varepsilon}(z)$ and Fubini's theorem to the right-hand side of~\eqref{eq:m-fub} yields
\begin{equation}\label{eq:m-lg}
 \begin{aligned}[b]
  &\int_{\Omega'}\varphi\Bigl(x,\bigl|\bigl(\zeta_\varepsilon*(Df\,\mathbf{1}_{\{|Df|>M\}})\bigr)(x)\bigr|\Bigr)\dx\\
  \le{}&c\int_{\Omega'}\fint_{B_{2\varepsilon}(z)}\varphi\bigl(x,|Df(x)|\,\mathbf{1}_{\{|Df|>M\}}(x)\bigr)\dx\dz\\
  \le{}&c\int_{\{|Df|>M\}}\varphi\bigl(x,|Df(x)|\bigr)\dx.
 \end{aligned}
\end{equation}

Combining~\eqref{eq:m-spl},~\eqref{eq:m-sm}, and~\eqref{eq:m-lg}, we obtain
\begin{equation*}
 \limsup_{\varepsilon\to0}\int_\Omega\varphi\bigl(x,|Df_\varepsilon(x)-Df(x)|\bigr)\dx
 \le c\int_{\{|Df|>M\}}\varphi\bigl(x,|Df(x)|\bigr)\dx.
\end{equation*}
Letting $M\to\infty$, we obtain
\begin{equation*}
  \lim_{\varepsilon\to0}\int_\Omega\varphi\bigl(x,|Df_\varepsilon(x)-Df(x)|\bigr)\dx=0.
\end{equation*} Selecting a sequence $\{\varepsilon_j\}_{j=1}^\infty\subset(0,d_0)$ converging to $0$ and setting $f_j\coloneqq f_{\varepsilon_j}\in C^\infty_0(\Omega')$, we obtain the desired conclusion.
\end{proof}

We recall the following standard iteration lemma~\cite[Lemma~6.1]{Gi03}.

\begin{lemma}\label{lem:iter}
Let $0<r_1<r_2$ and $Z\colon[r_1,r_2]\to[0,\infty)$ be a bounded function. Assume that there exist constants $A,B\ge0$, $\alpha>0$ and $\vartheta\in(0,1)$ such that
\begin{equation*}
 Z(\rho_1)\le\vartheta Z(\rho_2)+\frac{A}{(\rho_2-\rho_1)^\alpha}+B
 \qquad\text{for all }r_1\le\rho_1<\rho_2\le r_2.
\end{equation*}
Then there exists a constant $c=c\,(\alpha,\vartheta)>0$ such that
\begin{equation*}
 Z(r_1)\le c\,\Bigl(\frac{A}{(r_2-r_1)^\alpha}+B\Bigr).
\end{equation*}
\end{lemma}

\section{Interior Comparison Estimates}

In this section, we derive an interior comparison estimate between $\varphi(x,|Du|)$ and the gradient energy of an autonomous comparison solution. As a preliminary step, the following lemma extends the class of admissible test functions in~\eqref{eq:weak}.

\begin{lemma}\label{lem:test}
Let $u\in W^{1,1}_{\mathrm{loc}}(\Omega)$ with $\varphi(\cdot,|Du|)\in L^1_{\mathrm{loc}}(\Omega)$ be a weak solution to~\eqref{eq:pde}. If $\varphi$ satisfies the $(\delta,\tau,R)$-$\log$-$\mathrm{BMO}$ condition on $\Omega$ with $\delta\le\delta_2(n,p,q)$ and $\tau,R\in(0,1]$, then~\eqref{eq:weak} holds for every $\psi\in W^{1,1}_{\mathrm{loc}}(\Omega)$ satisfying $\supp\psi\Subset\Omega$ and $\int_\Omega\varphi(x,|D\psi|)\dx<\infty$.
\end{lemma}

\begin{proof}
Choose an open set $\Omega'$ with $\supp\psi\Subset\Omega'\Subset\Omega$. Applying Lemma~\ref{lem:moll} to $\psi$, we obtain a sequence $\{\psi_j\}_{j=1}^\infty\subset C^\infty_0(\Omega')$ such that
\begin{equation*}
  \lim_{j\to\infty}\int_\Omega\varphi\bigl(x,|D\psi_j-D\psi|\bigr)\dx=0.
\end{equation*}
Testing~\eqref{eq:weak} with $\psi_j\in C^\infty_0(\Omega')$ yields
\begin{equation*}
 \int_\Omega\bigl\langle\mathcal{A}(x,Du)-\mathcal{A}(x,F),\,D\psi_j\bigr\rangle\dx=0
 \qquad\text{for all }j\ge1.
\end{equation*}
Combining this identity with H{\"o}lder's inequality, we obtain
\begin{equation*}
 \begin{aligned}[b]
  &\biggl|\int_\Omega\bigl\langle\mathcal{A}(x,Du)-\mathcal{A}(x,F),\,D\psi\bigr\rangle\dx\biggr|\\
  ={}&\biggl|\int_\Omega\bigl\langle\mathcal{A}(x,Du)-\mathcal{A}(x,F),\,D\psi_j-D\psi\bigr\rangle\dx\biggr|\\
  \le{}&p\int_{\Omega'}\bigl(|Du|^{p-1}+|F|^{p-1}\bigr)|D\psi_j-D\psi|\dx
   +q\int_{\Omega'}a(x)\bigl(|Du|^{q-1}+|F|^{q-1}\bigr)|D\psi_j-D\psi|\dx\\
  \le{}&2p\,\biggl(\int_{\Omega'}\bigl(\varphi(x,|Du|)+\varphi(x,|F|)\bigr)\dx\biggr)^{\frac{p-1}{p}}\biggl(\int_\Omega\varphi\bigl(x,|D\psi_j-D\psi|\bigr)\dx\biggr)^{\frac{1}{p}}\\
  &+2q\,\biggl(\int_{\Omega'}\bigl(\varphi(x,|Du|)+\varphi(x,|F|)\bigr)\dx\biggr)^{\frac{q-1}{q}}\biggl(\int_\Omega\varphi\bigl(x,|D\psi_j-D\psi|\bigr)\dx\biggr)^{\frac{1}{q}}.
 \end{aligned}
\end{equation*}
Since $\varphi(\cdot,|Du|),\varphi(\cdot,|F|)\in L^1(\Omega')$, letting $j\to\infty$ proves~\eqref{eq:weak} for $\psi$.
\end{proof}

\begin{proposition}\label{prop:comp}
Let $\varphi$ satisfy the $(\delta,\tau,R)$-$\log$-$\mathrm{BMO}$ condition on $\Omega$ with $\delta,\tau,R\in(0,1]$, and $u\in W^{1,1}_{\mathrm{loc}}(\Omega)$ with $\varphi(\cdot,|Du|)\in L^1_{\mathrm{loc}}(\Omega)$ be a weak solution to~\eqref{eq:pde}. For any $\varepsilon\in(0,1)$, there exists $\delta_3=\delta_3(n,p,q,\varepsilon) \in (0, \frac{1}{2})$ such that if $\delta\le\delta_3$ and for $B_{8\rho}(x_0)\Subset\Omega$ with $8\rho\le R$, $\lambda\in(0,\frac{\tau}{|B_{8\rho}|}]$ it holds that
\begin{equation}\label{eq:c-hyp}
 \fint_{B_{8\rho}(x_0)}\varphi(x,|Du|)\dx\le\lambda,
 \qquad
 \fint_{B_{8\rho}(x_0)}\varphi(x,|F|)\dx\le\delta^2\lambda,
\end{equation}
then there exists a local minimizer $v\in W^{1,\varphi_{B_{8\rho}(x_0)}}\bigl(B_{4\rho}(x_0)\bigr)$ of $w\mapsto\int_{B_{4\rho}(x_0)}\varphi_{B_{8\rho}(x_0)}(|Dw|)\dx$ and a constant $L=L\,(n,p,q)\ge1$ such that
\begin{equation}\label{eq:c-out}
 \|Dv\|_{L^\infty(B_{2\rho}(x_0))}\le L\,\varphi_{B_{8\rho}(x_0)}^{-1}(\lambda)
 \quad\text{and}\quad
 \fint_{B_{2\rho}(x_0)}\bigl|\varphi(x,|Du|)-\varphi_{B_{8\rho}(x_0)}(|Dv|)\bigr|\dx\le\varepsilon\lambda.
\end{equation}
\end{proposition}

\begin{proof}
Throughout the proof, we omit the center $x_0$ from balls centered at $x_0$, and assume $\delta_3\le\min\{\delta_1,\delta_2\}$ (where $\delta_1$ is given by Lemma~\ref{lem:jn} with $m=\frac{p+1}{p-1}$ and $\delta_2$ is given by Lemma~\ref{lem:jen}), which will be further reduced in Step~3.
We divide the proof into three steps.

\medskip
\noindent\textbf{Step 1. Mollification estimates.}
Let $\eta\in\bigl(0,\frac{1}{8}\bigr)$, and write $u_\eta\coloneqq\zeta_{\eta\rho}*u\in C^\infty(\overline{B_{7\rho}})$, where $\zeta_{\eta\rho}(x)\coloneqq(\eta\rho)^{-n}\zeta\bigl(\frac{x}{\eta\rho}\bigr)$ is the standard radially symmetric mollifier supported in $B_{\eta\rho}(0)$.
For every $x\in B_{6\rho}$, we have $B_{\eta\rho}(x)\subset B_{8\rho}$ and $Du_\eta(x)=(\zeta_{\eta\rho}*Du)(x)$. In this step, we claim that there exists a constant $c=c\,(n,p,q)>0$ such that
\begin{equation}\label{eq:e-var}
 \fint_{B_{6\rho}}\varphi(x,|Du_\eta|)\dx
 \le c\,\lambda
\end{equation}
and
\begin{equation}\label{eq:e-err}
 \fint_{B_{6\rho}}\varphi\Bigl(x,\frac{|u_\eta-u|}{\eta\rho}\Bigr)\dx
 \le c\,\lambda.
\end{equation}
Moreover, we also claim that 
\begin{equation}\label{eq:e-lip}
 \|Du_\eta\|_{L^\infty(B_{6\rho})}
 \le c\,\eta^{-n}\varphi_{B_{8\rho}}^{-1}(\lambda),
\end{equation}
and
\begin{equation}\label{eq:e-bnd}
 \fint_{B_{4\rho}}\varphi_{B_{8\rho}}(|Du_\eta|)\dx
 \le c\,\bigl(1+\eta^{-n(q-1)}\delta\bigr)\lambda.
\end{equation}

We first prove~\eqref{eq:e-var} and~\eqref{eq:e-err}. For every $x\in B_{6\rho}$, we have
\begin{equation*}
 \begin{aligned}[b]
  |Du_\eta(x)|
  ={}&\Bigl|\int_{B_{\eta\rho}(x)}\zeta_{\eta\rho}(x-y)Du(y)\dy\Bigr|\\
  \le{}&\|\zeta\|_{L^\infty(B_1(0))}\,(\eta\rho)^{-n}\int_{B_{\eta\rho}(x)}|Du(y)|\dy\\
  ={}&\omega_n\|\zeta\|_{L^\infty(B_1(0))}\,\langle|Du|\rangle_{B_{\eta\rho}(x)}.
 \end{aligned}
\end{equation*}
By~\eqref{eq:d2}, it follows that
\begin{equation}\label{eq:e-red}
 \fint_{B_{6\rho}}\varphi(x,|Du_\eta|)\dx
 \le c\,\fint_{B_{6\rho}}\varphi\bigl(x,\langle|Du|\rangle_{B_{\eta\rho}(x)}\bigr)\dx.
\end{equation}
Taking any $\sigma\in(0,\eta\rho]$, for every $z\in B_{7\rho}$ and $x\in B_\sigma(z)$, since $2\sigma\le2\eta\rho<\frac{1}{4}\rho$, we have $B_\sigma(x)\subset B_{2\sigma}(z)\subset B_{8\rho}$ and hence $\langle|Du|\rangle_{B_\sigma(x)}\le2^n\langle|Du|\rangle_{B_{2\sigma}(z)}$. Moreover, we see $2\sigma\le R$ and $\int_{B_{2\sigma}(z)}\varphi(x,|Du|)\dx\le|B_{8\rho}|\lambda\le\tau$ by~\eqref{eq:c-hyp}. Applying~\eqref{eq:jen} from Lemma~\ref{lem:jen} gives
\begin{equation*}
  \fint_{B_\sigma(z)}\varphi\bigl(x,\langle|Du|\rangle_{B_\sigma(x)}\bigr)\dx
  \le c \,\fint_{B_{2\sigma}(z)}\varphi(x,|Du|)\dx.
\end{equation*}
Integrating the preceding inequality with respect to $z$ over $B_{7\rho}$ and applying Fubini's theorem, we obtain
\begin{equation*}
 \begin{aligned}[b]
  \int_{B_{6\rho}}\varphi\bigl(x,\langle|Du|\rangle_{B_\sigma(x)}\bigr)\dx
  \le{}&c\int_{B_{7\rho}}\fint_{B_{2\sigma}(z)}\varphi(x,|Du|)\dx\dz\\
  \le{}&c\int_{B_{8\rho}}\varphi(x,|Du|)\dx.
 \end{aligned}
\end{equation*}
Dividing by $\rho^n$ and using~\eqref{eq:c-hyp} yields
\begin{equation}\label{eq:b-avg}
 \fint_{B_{6\rho}}\varphi\bigl(x,\langle|Du|\rangle_{B_\sigma(x)}\bigr)\dx
 \le c\fint_{B_{8\rho}}\varphi(x,|Du|)\dx
 \le c\,\lambda
 \qquad\text{for all }\sigma\in(0,\eta\rho].
\end{equation}
Combining~\eqref{eq:e-red} with~\eqref{eq:b-avg} for $\sigma=\eta\rho$ gives~\eqref{eq:e-var}. To prove~\eqref{eq:e-err}, by the absolute continuity of $u$ on almost all lines, polar coordinates and Fubini's theorem, it holds for almost every $x\in B_{6\rho}$ that
\begin{equation*}
 \begin{aligned}[b]
  \frac{|u_\eta(x)-u(x)|}{\eta\rho}
  ={}&\Bigl|\int_{B_{\eta\rho}(x)}\zeta_{\eta\rho}(x-y)\frac{u(y)-u(x)}{\eta\rho}\dy\Bigr|\\
  \le{}&\|\zeta\|_{L^\infty(B_1(0))}\,(\eta\rho)^{-n}\int_{B_{\eta\rho}(x)}\frac{|u(y)-u(x)|}{\eta\rho}\dy\\
  \le{}&c\fint_{B_{\eta\rho}(x)}\int_0^1\bigl|Du\bigl(x+t(y-x)\bigr)\bigr|\,\frac{|y-x|}{\eta\rho}\,\dd t\dy\\
  \le{}&c\int_0^1\fint_{B_{\eta\rho}(x)}\bigl|Du\bigl(x+t(y-x)\bigr)\bigr|\dy\,\dd t\\
  ={}&c\int_0^1\langle|Du|\rangle_{B_{t\eta\rho}(x)}\,\dd t,
 \end{aligned}
\end{equation*}
the last equality being a change of variables $z=x+t(y-x)$.
By~\eqref{eq:d2}, Jensen's inequality, Fubini's theorem, and~\eqref{eq:b-avg} with $\sigma=t\eta\rho$, we conclude that
\begin{equation*}
 \fint_{B_{6\rho}}\varphi\Bigl(x,\frac{|u_\eta-u|}{\eta\rho}\Bigr)\dx
 \le c\int_0^1\fint_{B_{6\rho}}\varphi\bigl(x,\langle|Du|\rangle_{B_{t\eta\rho}(x)}\bigr)\dx\,\dd t
 \le c\,\lambda,
\end{equation*}
which proves~\eqref{eq:e-err}.

We next prove~\eqref{eq:e-lip}. The definition of $u_\eta$ and H{\"o}lder's inequality yield
\begin{equation}\label{eq:e-hol}
 \begin{aligned}[b]
  \sup_{x\in B_{6\rho}}|Du_\eta(x)|
  ={}&\sup_{x\in B_{6\rho}}\Bigl|\int_{B_{\eta\rho}(x)}\zeta_{\eta\rho}(x-z)Du(z)\dz\Bigr|\\
  \le{}&\|\zeta\|_{L^\infty(B_1(0))}\,(\eta\rho)^{-n}\int_{B_{8\rho}}|Du(z)|\dz\\
  \le{}&c\,\eta^{-n}\biggl(\fint_{B_{8\rho}}|Du(z)|^{\frac{p+1}{2}}\dz\biggr)^{\frac{2}{p+1}}.
 \end{aligned}
\end{equation}
If $|Du(x)|\ge\varphi_{B_{8\rho}}^{-1}(\lambda)$, then~\eqref{eq:d2} gives
\begin{equation*}
 \Bigl(\frac{|Du|}{\varphi_{B_{8\rho}}^{-1}(\lambda)}\Bigr)^p\varphi\bigl(x,\varphi_{B_{8\rho}}^{-1}(\lambda)\bigr)
 \le\varphi(x,|Du|),
\end{equation*}
whereas if $|Du(x)|<\varphi_{B_{8\rho}}^{-1}(\lambda)$, we have $\Bigl(\frac{|Du|}{\varphi_{B_{8\rho}}^{-1}(\lambda)}\Bigr)^p\le1$. In both cases, Young's inequality implies
\begin{equation}\label{eq:u-ptw}
 \begin{aligned}[b]
  \Bigl(\frac{|Du|}{\varphi_{B_{8\rho}}^{-1}(\lambda)}\Bigr)^{\frac{p+1}{2}}
  \le{}&1+\biggl(\frac{\varphi(x,|Du|)}{\lambda}\cdot\frac{\lambda}{\varphi\bigl(x,\varphi_{B_{8\rho}}^{-1}(\lambda)\bigr)}\biggr)^{\frac{p+1}{2p}}\\
  \le{}&1+\frac{\varphi(x,|Du|)}{\lambda}+\Bigl(\frac{\lambda}{\varphi\bigl(x,\varphi_{B_{8\rho}}^{-1}(\lambda)\bigr)}\Bigr)^{\frac{p+1}{p-1}}.
 \end{aligned}
\end{equation}
We note that $8\rho\le R$ and $\int_{B_{8\rho}}\varphi\bigl(x,\varphi_{B_{8\rho}}^{-1}(\lambda)\bigr)\dx=|B_{8\rho}|\lambda\le\tau$, which allows us to apply Lemma~\ref{lem:jn} on $B_{8\rho}$ with $t=\varphi_{B_{8\rho}}^{-1}(\lambda)$ and $m=\frac{p+1}{p-1}$. Then by~\eqref{eq:jn-r}, we obtain
\begin{equation}\label{eq:p-rat}
 \fint_{B_{8\rho}}\Bigl(\frac{\lambda}{\varphi\bigl(x,\varphi_{B_{8\rho}}^{-1}(\lambda)\bigr)}\Bigr)^{\frac{p+1}{p-1}}\dx\le2.
\end{equation}
Averaging~\eqref{eq:u-ptw} over $B_{8\rho}$ and using~\eqref{eq:c-hyp} and~\eqref{eq:p-rat} gives
\begin{equation}\label{eq:u-r0}
 \fint_{B_{8\rho}}\Bigl(\frac{|Du|}{\varphi_{B_{8\rho}}^{-1}(\lambda)}\Bigr)^{\frac{p+1}{2}}\dx\le4.
\end{equation}
Combining~\eqref{eq:e-hol} and~\eqref{eq:u-r0} yields~\eqref{eq:e-lip}.

We now prove~\eqref{eq:e-bnd}. 
It is clear that
\begin{equation*}
\varphi_{B_{8\rho}}\bigl(|Du_\eta(x)|\bigr)
=|Du_\eta(x)|^p+a_{B_{8\rho}}|Du_\eta(x)|^q
\end{equation*}
For the $p$-growth term, Jensen's inequality gives
\begin{equation*}
 |Du_\eta(x)|^p
 \le\biggl(\int_{B_{8\rho}}\zeta_{\eta\rho}(x-z)|Du(z)|\dz\biggr)^p
 \le\int_{B_{8\rho}}\zeta_{\eta\rho}(x-z)|Du(z)|^p\dz.
\end{equation*}
For the $q$-growth term, we see $a_{B_{8\rho}}=\min\bigl\{a(z),a_{B_{8\rho}}\bigr\}+\bigl(a_{B_{8\rho}}-a(z)\bigr)_+$, then by Young's inequality, we obtain
\begin{equation*}
 \begin{aligned}[b]
  a_{B_{8\rho}}|Du_\eta(x)|^q
  \le{}&a_{B_{8\rho}}|Du_\eta(x)|^{q-1}\int_{B_{8\rho}}\zeta_{\eta\rho}(x-z)|Du(z)|\dz\\
  ={}&\int_{B_{8\rho}}\zeta_{\eta\rho}(x-z)\min\bigl\{a(z),a_{B_{8\rho}}\bigr\}|Du_\eta(x)|^{q-1}|Du(z)|\dz\\
  &+\int_{B_{8\rho}}\zeta_{\eta\rho}(x-z)\bigl(a_{B_{8\rho}}-a(z)\bigr)_+|Du_\eta(x)|^{q-1}|Du(z)|\dz\\
  \le{}&\frac{q-1}{q}a_{B_{8\rho}}|Du_\eta(x)|^q+\frac{1}{q}\int_{B_{8\rho}}\zeta_{\eta\rho}(x-z)a(z)|Du(z)|^q\dz\\
  &+\int_{B_{8\rho}}\zeta_{\eta\rho}(x-z)\bigl|a(z)-a_{B_{8\rho}}\bigr|\,|Du_\eta(x)|^{q-1}|Du(z)|\dz.
 \end{aligned}
\end{equation*}
Absorbing the first term into the left-hand side, we have
\begin{equation*}
  a_{B_{8\rho}}|Du_\eta(x)|^q
  \le\int_{B_{8\rho}}\zeta_{\eta\rho}(x-z)\Bigl(a(z)|Du(z)|^q+q\|Du_\eta\|_{L^\infty(B_{6\rho})}^{q-1}\bigl|a(z)-a_{B_{8\rho}}\bigr|\,|Du(z)|\Bigr)\dz.
\end{equation*}
Combining $p$-growth and $q$-growth estimates, it follows that
\begin{equation}\label{eq:e-ptw}
  \varphi_{B_{8\rho}}\bigl(|Du_\eta(x)|\bigr)
  \le\int_{B_{8\rho}}\zeta_{\eta\rho}(x-z)\Bigl(\varphi\bigl(z,|Du(z)|\bigr)+q\|Du_\eta\|_{L^\infty(B_{6\rho})}^{q-1}\bigl|a(z)-a_{B_{8\rho}}\bigr|\,|Du(z)|\Bigr)\dz.
\end{equation}
Integrating above inequality over $B_{4\rho}$, and applying Fubini's theorem, we obtain
\begin{equation}\label{eq:b4}
 \begin{aligned}[b]
  &\int_{B_{4\rho}}\varphi_{B_{8\rho}}\bigl(|Du_\eta(x)|\bigr)\dx\\
  \le{}&\int_{B_{8\rho}}\biggl(\int_{B_{4\rho}}\zeta_{\eta\rho}(x-z)\dx\biggr)\Bigl(\varphi\bigl(z,|Du(z)|\bigr)+q\|Du_\eta\|_{L^\infty(B_{6\rho})}^{q-1}\bigl|a(z)-a_{B_{8\rho}}\bigr|\,|Du(z)|\Bigr)\dz\\
  \le{}&\int_{B_{8\rho}}\varphi\bigl(z,|Du(z)|\bigr)\dz+q\|Du_\eta\|_{L^\infty(B_{6\rho})}^{q-1}\int_{B_{8\rho}}\bigl|a(z)-a_{B_{8\rho}}\bigr|\,|Du(z)|\dz.
 \end{aligned}
\end{equation}
To estimate the second term on the right-hand side of~\eqref{eq:b4}, we note that
\begin{equation*}
 \begin{aligned}[b]
  \varphi\bigl(x,\varphi_{B_{8\rho}}^{-1}(\lambda)\bigr)-\lambda
  ={}&\varphi\bigl(x,\varphi_{B_{8\rho}}^{-1}(\lambda)\bigr)-\varphi_{B_{8\rho}}\bigl(\varphi_{B_{8\rho}}^{-1}(\lambda)\bigr)\\
  ={}&\bigl(a(x)-a_{B_{8\rho}}\bigr)\bigl(\varphi_{B_{8\rho}}^{-1}(\lambda)\bigr)^q
 \end{aligned}
\end{equation*}
for all $x\in B_{8\rho}$, so~\eqref{eq:jn-d} in Lemma~\ref{lem:jn} (with $t=\varphi_{B_{8\rho}}^{-1}(\lambda)$ and $m=\frac{p+1}{p-1}$) yields
\begin{equation}\label{eq:a-osc}
 \begin{aligned}[b]
  &\bigl(\varphi_{B_{8\rho}}^{-1}(\lambda)\bigr)^q\biggl(\fint_{B_{8\rho}}\bigl|a(x)-a_{B_{8\rho}}\bigr|^{\frac{p+1}{p-1}}\dx\biggr)^{\frac{p-1}{p+1}}\\
  ={}&\lambda\,\biggl(\fint_{B_{8\rho}}\Bigl|\frac{\varphi\bigl(x,\varphi_{B_{8\rho}}^{-1}(\lambda)\bigr)-\varphi_{B_{8\rho}}\bigl(\varphi_{B_{8\rho}}^{-1}(\lambda)\bigr)}{\varphi_{B_{8\rho}}\bigl(\varphi_{B_{8\rho}}^{-1}(\lambda)\bigr)}\Bigr|^{\frac{p+1}{p-1}}\dx\biggr)^{\frac{p-1}{p+1}}
   \le c\,\delta\lambda.
 \end{aligned}
\end{equation}
By ~\eqref{eq:e-lip},~\eqref{eq:u-r0} and~\eqref{eq:a-osc}, we obtain
\begin{equation}\label{eq:e-cof}
 \begin{aligned}[b]
  &\|Du_\eta\|_{L^\infty(B_{6\rho})}^{q-1}\fint_{B_{8\rho}}\bigl|a(z)-a_{B_{8\rho}}\bigr|\,|Du(z)|\dz\\
  \le{}&\|Du_\eta\|_{L^\infty(B_{6\rho})}^{q-1}\,\biggl(\fint_{B_{8\rho}}\bigl|a(z)-a_{B_{8\rho}}\bigr|^{\frac{p+1}{p-1}}\dz\biggr)^{\frac{p-1}{p+1}}\biggl(\fint_{B_{8\rho}}|Du(z)|^{\frac{p+1}{2}}\dz\biggr)^{\frac{2}{p+1}}\\
  \le{}&c\,\eta^{-n(q-1)}\bigl(\varphi_{B_{8\rho}}^{-1}(\lambda)\bigr)^q\,\biggl(\fint_{B_{8\rho}}\bigl|a(z)-a_{B_{8\rho}}\bigr|^{\frac{p+1}{p-1}}\dz\biggr)^{\frac{p-1}{p+1}}\\
  \le{}&c\,\eta^{-n(q-1)}\delta\lambda.
 \end{aligned}
\end{equation}
Combining~\eqref{eq:b4},~\eqref{eq:c-hyp} and~\eqref{eq:e-cof}, we arrive at ~\eqref{eq:e-bnd}.

\medskip
\noindent\textbf{Step 2. Autonomous comparison problem.}
Since $u_\eta\in C^\infty(\overline{B_{7\rho}})$ and $\varphi_{B_{8\rho}}$ is strictly convex, there exists a unique minimizer $v\in u_\eta+W^{1,1}_0(B_{4\rho})$ with $\varphi_{B_{8\rho}}(|Dv|)\in L^1(B_{4\rho})$ of the autonomous functional
\begin{equation*}
 w\mapsto\int_{B_{4\rho}}\varphi_{B_{8\rho}}(|Dw|)\dx.
\end{equation*}
The Lipschitz estimate in~\cite[Lemma~4.12]{HaO22} implies that
\begin{equation*}
\|Dv\|_{L^\infty(B_{2\rho})}
 \le c\fint_{B_{4\rho}}|Dv|\dx.
\end{equation*}
Furthermore, by the minimality of $v$ and~\eqref{eq:e-bnd}, we have
\begin{equation}\label{eq:v-lip}
 \|Dv\|_{L^\infty(B_{2\rho})}
 \le c\fint_{B_{4\rho}}|Dv|\dx
 \le c\,\bigl(1+\eta^{-n(q-1)}\delta\bigr)^{\frac{1}{p}}\varphi_{B_{8\rho}}^{-1}(\lambda).
\end{equation}
Moreover, we also claim that
\begin{equation}\label{eq:v-dif}
 \fint_{B_{4\rho}}\bigl(\varphi(x,|Dv|)-\varphi(x,|Du_\eta|)\bigr)\dx
  \le c\,\eta^{-nq}\delta\lambda.
\end{equation}
In what follows, we prove~\eqref{eq:v-dif}. 
It is clear that
\begin{equation}\label{eq:v-spl}
 \begin{aligned}[b]
  &\fint_{B_{4\rho}}\bigl(\varphi(x,|Dv|)-\varphi(x,|Du_\eta|)\bigr)\dx\\
  \le{}&\fint_{B_{4\rho}}\bigl(\varphi_{B_{8\rho}}(|Dv|)-\varphi_{B_{8\rho}}(|Du_\eta|)\bigr)\dx\\
  &+\fint_{B_{4\rho}}\bigl|a(x)-a_{B_{8\rho}}\bigr|\,|Du_\eta|^q\dx
  +\fint_{B_{4\rho}}\bigl|a(x)-a_{B_{8\rho}}\bigr|\,|Dv|^q\dx.
 \end{aligned}
\end{equation}
The minimality of $v$ implies that the first term on the right-hand side of~\eqref{eq:v-spl} is nonpositive. For the second term, since $B_{4\rho}\subset B_{6\rho}$, by~\eqref{eq:e-lip}, \eqref{eq:a-osc} and H{\"o}lder's inequality we have
\begin{equation}\label{eq:ea}
 \begin{aligned}[b]
  &\fint_{B_{6\rho}}\bigl|a(x)-a_{B_{8\rho}}\bigr|\,|Du_\eta|^q\dx\\
  \le{}&c\,\|Du_\eta\|_{L^\infty(B_{6\rho})}^q\fint_{B_{8\rho}}\bigl|a(x)-a_{B_{8\rho}}\bigr|\dx\\
  \le{}&c\,\eta^{-nq}\delta\lambda.
 \end{aligned}
\end{equation}
Now we just need to estimate the third term on the right-hand side of~\eqref{eq:v-spl}. To this end, H{\"o}lder's inequality gives
\begin{equation}\label{eq:va-h}
 \fint_{B_{4\rho}}\bigl|a(x)-a_{B_{8\rho}}\bigr|\,|Dv|^q\dx
 \le c\,\biggl(\fint_{B_{8\rho}}\bigl|a(x)-a_{B_{8\rho}}\bigr|^{\frac{p+1}{p-1}}\dx\biggr)^{\frac{p-1}{p+1}}\biggl(\fint_{B_{4\rho}}|Dv|^{\frac{q(p+1)}{2}}\dx\biggr)^{\frac{2}{p+1}}.
\end{equation}
By~\eqref{eq:d2}, for all $t\ge\eta^{-n}\varphi_{B_{8\rho}}^{-1}(\lambda)$ we have $\Bigl(\frac{t}{\eta^{-n}\varphi_{B_{8\rho}}^{-1}(\lambda)}\Bigr)^p \le \frac{\varphi_{B_{8\rho}}(t)}{\varphi_{B_{8\rho}}(\eta^{-n}\varphi_{B_{8\rho}}^{-1}(\lambda))}$, so that
\begin{equation}\label{eq:v-ptw}
 \Bigl(\frac{|Dv|}{\eta^{-n}\varphi_{B_{8\rho}}^{-1}(\lambda)}\Bigr)^{\frac{q(p+1)}{2}}
 \le 1+\Biggl(\frac{\varphi_{B_{8\rho}}(|Dv|)}{\varphi_{B_{8\rho}}\bigl(\eta^{-n}\varphi_{B_{8\rho}}^{-1}(\lambda)\bigr)}\Biggr)^{\frac{q(p+1)}{2p}}.
\end{equation}
Applying~\cite[Lemma~4.15]{HaO22} to $v$ and using \eqref{eq:e-lip}, we have
\begin{equation}\label{eq:v-hi}
 \begin{aligned}[b]
  \fint_{B_{4\rho}}\varphi_{B_{8\rho}}(|Dv|)^{\frac{q(p+1)}{2p}}\dx
  \le{}&c\fint_{B_{4\rho}}\varphi_{B_{8\rho}}(|Du_\eta|)^{\frac{q(p+1)}{2p}}\dx\\
  \le{}&c\,\varphi_{B_{8\rho}}\bigl(\eta^{-n}\varphi_{B_{8\rho}}^{-1}(\lambda)\bigr)^{\frac{q(p+1)}{2p}}.
 \end{aligned}
\end{equation}
Combining~\eqref{eq:v-ptw} and~\eqref{eq:v-hi}, we obtain
\begin{equation}\label{eq:v-lp}
 \biggl(\fint_{B_{4\rho}}|Dv|^{\frac{q(p+1)}{2}}\dx\biggr)^{\frac{2}{q(p+1)}}
 \le c\,\eta^{-n}\varphi_{B_{8\rho}}^{-1}(\lambda).
\end{equation}
Using~\eqref{eq:a-osc}, \eqref{eq:va-h} and~\eqref{eq:v-lp}, we conclude that
\begin{equation}\label{eq:va}
 \fint_{B_{4\rho}}\bigl|a(x)-a_{B_{8\rho}}\bigr|\,|Dv|^q\dx
 \le c\,\eta^{-nq}\delta\lambda.
\end{equation}
By \eqref{eq:v-spl}, \eqref{eq:ea} and \eqref{eq:va}, we obtain~\eqref{eq:v-dif}.

\medskip
\noindent\textbf{Step 3. Comparison estimates.}
By the triangle inequality, we first have
\begin{equation}\label{eq:c-tri}
 \begin{aligned}[b]
  &\fint_{B_{2\rho}}\bigl|\varphi(x,|Du|)-\varphi_{B_{8\rho}}(|Dv|)\bigr|\dx\\
  \le{}&\fint_{B_{2\rho}}\bigl|\varphi(x,|Du|)-\varphi(x,|Dv|)\bigr|\dx
   +\|Dv\|_{L^\infty(B_{2\rho})}^q\fint_{B_{2\rho}}\bigl|a(x)-a_{B_{8\rho}}\bigr|\dx.
 \end{aligned}
\end{equation}
By~\eqref{eq:a-osc} and \eqref{eq:v-lip}, we obtain
\begin{equation}\label{eq:c-frz}
 \begin{aligned}[b]
  &\|Dv\|_{L^\infty(B_{2\rho})}^q\fint_{B_{2\rho}}\bigl|a(x)-a_{B_{8\rho}}\bigr|\dx\\
  \le{}&c\,\bigl(1+\eta^{-n(q-1)}\delta\bigr)^{\frac{q}{p}}\bigl(\varphi_{B_{8\rho}}^{-1}(\lambda)\bigr)^q\fint_{B_{8\rho}}\bigl|a(x)-a_{B_{8\rho}}\bigr|\dx\\
  \le{}&c\,\bigl(1+\eta^{-n(q-1)}\delta\bigr)^{\frac{q}{p}}\delta\lambda.
 \end{aligned}
\end{equation}
To estimate the first term on the right-hand side of~\eqref{eq:c-tri}, we note that $\bigl|\varphi(x,|Du|)-\varphi(x,|Dv|)\bigr| \le\varphi'\bigl(x,|Du|+|Dv|\bigr)|Dv-Du|$ due to the mean value theorem. Then, by \cite[Proposition~3.8(2)]{HaO22}, we have
\begin{equation*}
 \begin{aligned}[b]
  &\bigl|\varphi(x,|Du|)-\varphi(x,|Dv|)\bigr|\\
  \le{}&\Bigl(\bigl(|Du|+|Dv|\bigr)\varphi'\bigl(x,|Du|+|Dv|\bigr)\Bigr)^{\frac{1}{2}}
   \biggl(\frac{\varphi'\bigl(x,|Du|+|Dv|\bigr)}{|Du|+|Dv|}|Dv-Du|^2\biggr)^{\frac{1}{2}}\\
  \le{}&c\,\bigl(\varphi(x,|Du|)+\varphi(x,|Dv|)\bigr)^{\frac{1}{2}}
   \Bigl(\varphi(x,|Dv|)-\varphi(x,|Du|)-\bigl\langle\mathcal{A}(x,Du),Dv-Du\bigr\rangle\Bigr)^{\frac{1}{2}}.
 \end{aligned}
\end{equation*}
Using \eqref{eq:c-hyp}, \eqref{eq:e-var} and \eqref{eq:v-dif}, we obtain
\begin{equation}\label{eq:c-red}
 \begin{aligned}[b]
  &\fint_{B_{2\rho}}\bigl|\varphi(x,|Du|)-\varphi(x,|Dv|)\bigr|\dx\\
  \le{}&c\,\bigl(1+\eta^{-nq}\delta\bigr)^{\frac{1}{2}}\lambda^{\frac{1}{2}}\biggl(\fint_{B_{4\rho}}\Bigl(\varphi(x,|Dv|)-\varphi(x,|Du|)-\bigl\langle\mathcal{A}(x,Du),Dv-Du\bigr\rangle\Bigr)\dx\biggr)^{\frac{1}{2}}.
 \end{aligned}
\end{equation}
Furthermore, we split the integral average on the right-hand side of~\eqref{eq:c-red} as
\begin{equation}\label{eq:r-spl}
 \begin{aligned}[b]
  &\fint_{B_{4\rho}}\Bigl(\varphi(x,|Dv|)-\varphi(x,|Du|)-\bigl\langle\mathcal{A}(x,Du),Dv-Du\bigr\rangle\Bigr)\dx\\
  ={}&\fint_{B_{4\rho}}\bigl(\varphi(x,|Dv|)-\varphi(x,|Du_\eta|)\bigr)\dx
   -\fint_{B_{4\rho}}\bigl\langle\mathcal{A}(x,Du),Dv-Du_\eta\bigr\rangle\dx\\
  &+\fint_{B_{4\rho}}\Bigl(\varphi(x,|Du_\eta|)-\varphi(x,|Du|)-\bigl\langle\mathcal{A}(x,Du),Du_\eta-Du\bigr\rangle\Bigr)\dx.
 \end{aligned}
\end{equation}
The first term on the right-hand side of~\eqref{eq:r-spl} is bounded by $c\,\eta^{-nq}\delta\lambda$ via~\eqref{eq:v-dif}. For the second term, we see $\fint_{B_{4\rho}}\varphi\bigl(x,|D(v-u_\eta)|\bigr)\dx\le c\,\bigl(1+\eta^{-nq}\delta\bigr)\lambda<\infty$ by~\eqref{eq:d2}, \eqref{eq:e-var} and~\eqref{eq:v-dif}. Since $\delta\le\delta_2$, Lemma~\ref{lem:test} allows us to test~\eqref{eq:weak} with $v-u_\eta$. Thus by \eqref{eq:c-hyp} we obtain
\begin{equation}\label{eq:lin-v}
 \begin{aligned}[b]
  &\Bigl|\fint_{B_{4\rho}}\bigl\langle\mathcal{A}(x,Du),Dv-Du_\eta\bigr\rangle\dx\Bigr|
  =\Bigl|\fint_{B_{4\rho}}\bigl\langle\mathcal{A}(x,F),D(v-u_\eta)\bigr\rangle\dx\Bigr|\\
  \le{}&p\,\biggl(\fint_{B_{4\rho}}\varphi(x,|F|)\dx\biggr)^{\frac{p-1}{p}}\biggl(\fint_{B_{4\rho}}\varphi\bigl(x,|D(v-u_\eta)|\bigr)\dx\biggr)^{\frac{1}{p}}\\
  &+q\,\biggl(\fint_{B_{4\rho}}\varphi(x,|F|)\dx\biggr)^{\frac{q-1}{q}}\biggl(\fint_{B_{4\rho}}\varphi\bigl(x,|D(v-u_\eta)|\bigr)\dx\biggr)^{\frac{1}{q}}\\
  \le{}&c\,\bigl(1+\eta^{-nq}\delta\bigr)^{\frac{1}{p}}\delta^{\frac{2(p-1)}{p}}\lambda.
 \end{aligned}
\end{equation}
For the third term on the right-hand side of~\eqref{eq:r-spl}, we choose $\chi\in C^\infty_0(B_{6\rho})$ with $0\le\chi\le1$, $\chi\equiv1$ on $B_{4\rho}$ and $\|D\chi\|_{L^\infty(B_{6\rho})}\le\frac{2}{\rho}$. Since $D\bigl(\chi(u_\eta-u)\bigr)=\chi(Du_\eta-Du)+(u_\eta-u)D\chi$ and $|(u_\eta-u)D\chi|\le2\eta\,\frac{|u_\eta-u|}{\eta\rho}$, by \eqref{eq:c-hyp}, \eqref{eq:e-var} and~\eqref{eq:e-err} we have
\begin{equation}\label{eq:chi}
 \begin{aligned}[b]
  &\fint_{B_{6\rho}}\varphi\Bigl(x,\bigl|D\bigl(\chi(u_\eta-u)\bigr)\bigr|\Bigr)\dx\\
  \le{}&c\fint_{B_{6\rho}}\biggl(\varphi(x,|Du_\eta|)+\varphi(x,|Du|)+\varphi\Bigl(x,\frac{|u_\eta-u|}{\eta\rho}\Bigr)\biggr)\dx
   \le c\,\lambda<\infty.
 \end{aligned}
\end{equation}
Since $\delta\le\delta_2$, Lemma~\ref{lem:test} allows us to test~\eqref{eq:weak} with $\chi(u_\eta-u)$. By convexity of $z\mapsto\varphi(x,|z|)$, the integrand $\varphi(x,|Du_\eta|)-\varphi(x,|Du|)-\bigl\langle\mathcal{A}(x,Du),Du_\eta-Du\bigr\rangle$ is nonnegative a.e.\ in $B_{6\rho}$, which allows us to pass from $B_{4\rho}$ to $B_{6\rho}$ with the weight $\chi$. Thus, using~\eqref{eq:weak} for $\psi=\chi(u_\eta-u)$, we obtain
\begin{equation}\label{eq:cut}
 \begin{aligned}[b]
  &\fint_{B_{4\rho}}\Bigl(\varphi(x,|Du_\eta|)-\varphi(x,|Du|)-\bigl\langle\mathcal{A}(x,Du),Du_\eta-Du\bigr\rangle\Bigr)\dx\\
  \le{}&c\fint_{B_{6\rho}}\chi\bigl(\varphi(x,|Du_\eta|)-\varphi(x,|Du|)\bigr)\dx\\
  &+c\,\Bigl|\fint_{B_{6\rho}}\bigl\langle\mathcal{A}(x,F),D\bigl(\chi(u_\eta-u)\bigr)\bigr\rangle\dx\Bigr|
   +c\,\Bigl|\fint_{B_{6\rho}}(u_\eta-u)\bigl\langle\mathcal{A}(x,Du),D\chi\bigr\rangle\dx\Bigr|.
 \end{aligned}
\end{equation}
For the first term on the right-hand side of~\eqref{eq:cut}, using $0\le\chi\le1$, Fubini's theorem, $\int_{B_{6\rho}}\zeta_{\eta\rho}(x-z)\dx\le1$, \eqref{eq:c-hyp}, \eqref{eq:e-ptw}, \eqref{eq:e-cof} and~\eqref{eq:ea}, we obtain
\begin{equation}\label{eq:cut1}
 \begin{aligned}[b]
  &\fint_{B_{6\rho}}\chi\bigl(\varphi(x,|Du_\eta|)-\varphi(x,|Du|)\bigr)\dx\\
  \le{}&\fint_{B_{6\rho}}\chi\bigl(\varphi_{B_{8\rho}}(|Du_\eta|)-\varphi(x,|Du|)\bigr)\dx
   +\fint_{B_{6\rho}}\bigl|a(x)-a_{B_{8\rho}}\bigr|\,|Du_\eta|^q\dx\\
  \le{}&\fint_{B_{6\rho}}\chi(x)\biggl(\int_{B_{8\rho}}\zeta_{\eta\rho}(x-z)\varphi\bigl(z,|Du(z)|\bigr)\dz-\varphi\bigl(x,|Du(x)|\bigr)\biggr)\dx\\
  &+c\,\|Du_\eta\|_{L^\infty(B_{6\rho})}^{q-1}\fint_{B_{8\rho}}\bigl|a(z)-a_{B_{8\rho}}\bigr|\,|Du(z)|\dz
   +\fint_{B_{6\rho}}\bigl|a(x)-a_{B_{8\rho}}\bigr|\,|Du_\eta|^q\dx\\
  \le{}&c\fint_{B_{8\rho}}\biggl(\int_{B_{6\rho}}\chi(x)\zeta_{\eta\rho}(x-z)\dx-\chi(z)\biggr)\varphi\bigl(z,|Du(z)|\bigr)\dz
   +c\,\eta^{-nq}\delta\lambda\\
  \le{}&c\fint_{B_{8\rho}}\bigl|(\zeta_{\eta\rho}*\chi)(z)-\chi(z)\bigr|\varphi\bigl(z,|Du(z)|\bigr)\dz
   +c\,\eta^{-nq}\delta\lambda\\
  \le{}&c\,\bigl(\eta+\eta^{-nq}\delta\bigr)\lambda,
 \end{aligned}
\end{equation}
where in the last step we used $\bigl|(\zeta_{\eta\rho}*\chi)(z)-\chi(z)\bigr|\le\eta\rho\|D\chi\|_{L^\infty(B_{6\rho})}\le2\eta$.
For the second term on the right-hand side of~\eqref{eq:cut}, a similar argument to~\eqref{eq:lin-v} together with~\eqref{eq:c-hyp} and~\eqref{eq:chi} gives
\begin{equation}\label{eq:cut2}
 \Bigl|\fint_{B_{6\rho}}\bigl\langle\mathcal{A}(x,F),D\bigl(\chi(u_\eta-u)\bigr)\bigr\rangle\dx\Bigr|
 \le c\,\delta^{\frac{2(p-1)}{p}}\lambda.
\end{equation}
For the third term, by $|(u_\eta-u)D\chi|\le2\eta\,\frac{|u_\eta-u|}{\eta\rho}$, Young's inequality, \eqref{eq:c-hyp} and~\eqref{eq:e-err}, we have
\begin{equation}\label{eq:cut3}
 \Bigl|\fint_{B_{6\rho}}(u_\eta-u)\bigl\langle\mathcal{A}(x,Du),D\chi\bigr\rangle\dx\Bigr|
 \le c\,\eta\fint_{B_{6\rho}}\biggl(\varphi(x,|Du|)+\varphi\Bigl(x,\frac{|u_\eta-u|}{\eta\rho}\Bigr)\biggr)\dx
 \le c\,\eta\lambda.
\end{equation}
Putting~\eqref{eq:cut1}, \eqref{eq:cut2} and~\eqref{eq:cut3} into~\eqref{eq:cut}, we arrive at
\begin{equation}\label{eq:e-rem}
 \begin{aligned}[b]
  &\fint_{B_{4\rho}}\Bigl(\varphi(x,|Du_\eta|)-\varphi(x,|Du|)-\bigl\langle\mathcal{A}(x,Du),Du_\eta-Du\bigr\rangle\Bigr)\dx\\
  \le{}&c\,\bigl(\eta+\eta^{-nq}\delta+\delta^{\frac{2(p-1)}{p}}\bigr)\lambda
  \le c\,\bigl(\eta+\eta^{-nq}\delta^{\frac{p-1}{p}}\bigr)\lambda.
 \end{aligned}
\end{equation}
Combining~\eqref{eq:v-dif}, \eqref{eq:r-spl}, \eqref{eq:lin-v} and~\eqref{eq:e-rem}, we obtain
\begin{equation}\label{eq:v-rem}
 \begin{aligned}[b]
  &\fint_{B_{4\rho}}\Bigl(\varphi(x,|Dv|)-\varphi(x,|Du|)-\bigl\langle\mathcal{A}(x,Du),Dv-Du\bigr\rangle\Bigr)\dx\\
  \le{}&c\,\Bigl(\eta+\eta^{-nq}\delta^{\frac{p-1}{p}}+\bigl(1+\eta^{-nq}\delta\bigr)^{\frac{1}{p}}\delta^{\frac{2(p-1)}{p}}\Bigr)\lambda\\
  \le{}&c\,\bigl(\eta+\eta^{-nq}\delta^{\frac{p-1}{p}}\bigr)\lambda.
 \end{aligned}
\end{equation}
Combining~\eqref{eq:c-tri}--\eqref{eq:c-red} and~\eqref{eq:v-rem}, we obtain
\begin{equation}\label{eq:c-fin}
 \begin{aligned}[b]
  &\fint_{B_{2\rho}}\bigl|\varphi(x,|Du|)-\varphi_{B_{8\rho}}(|Dv|)\bigr|\dx\\
  \le{}&c\,\bigl(1+\eta^{-nq}\delta\bigr)^{\frac{1}{2}}\bigl(\eta+\eta^{-nq}\delta^{\frac{p-1}{p}}\bigr)^{\frac{1}{2}}\lambda
   +c\,\bigl(1+\eta^{-nq}\delta\bigr)^{\frac{q}{p}}\delta\lambda\\
  \le{}&c_2\,\bigl(1+\eta^{-nq}\delta^{\frac{p-1}{p}}\bigr)^{\frac{q}{p}}\bigl(\eta+\eta^{-nq}\delta^{\frac{p-1}{p}}\bigr)^{\frac{1}{2}}\lambda,
 \end{aligned}
\end{equation}
where $c_2 = c_2\,(n,p,q)$.
For any $\varepsilon\in(0,1)$, we can fix $\eta=\eta(n,p,q,\varepsilon)\in\bigl(0,\frac{1}{8}\bigr)$ small enough such that $c_2\,2^{\frac{q}{p}+\frac{1}{2}}\eta^{\frac{1}{2}}\le\varepsilon$, and then choose $\delta_3=\delta_3(n,p,q,\varepsilon)\in\bigl(0,\min\{\delta_1,\delta_2\}\bigr)$ satisfying $\delta_3^{\frac{p-1}{p}}\le\eta^{1+nq}$. 
Since $\delta\le\delta_3$ implies $\eta^{-n(q-1)}\delta<1$, \eqref{eq:v-lip} yields the first inequality in~\eqref{eq:c-out}. Moreover, \eqref{eq:c-fin} gives the second inequality in~\eqref{eq:c-out}, which completes the proof.
\end{proof}

\section{Proof of the Main Theorem}

We prove Theorem~\ref{thm:main} via the exit-time argument of Colombo and Mingione~\cite[Section~4]{CoM16}, combined with the comparison estimate of Proposition~\ref{prop:comp}.

\begin{proof}[Proof of Theorem~\ref{thm:main}]
In this proof, we omit the center $x_0$ from balls centered at $x_0$. For any ball $B=B_\rho(y)$ and $k>0$, we write $kB\coloneqq B_{k\rho}(y)$. The proof is divided into three steps.

\medskip
\noindent\textbf{Step 1. Exit-time covering.}
Let $\varepsilon\in(0,1)$ be a parameter to be fixed in Step~3 depending only on $n,p,q$ and $\gamma$, and $\delta\coloneqq\delta_3(n,p,q,\varepsilon)\in\bigl(0,\frac{1}{2}\bigr)$ from Proposition~\ref{prop:comp}. For $r\le\rho_1<\rho_2\le2r$, we denote
\begin{equation*}
 \lambda_0\coloneqq\frac{1}{4}\Bigl(\frac{40r}{\rho_2-\rho_1}\Bigr)^n\fint_{B_{2r}}\Bigl(\varphi(x,|Du|)+\frac{\varphi(x,|F|)}{\varepsilon\delta^2}\Bigr)\dx.
\end{equation*}
In this step, we claim that for any $\lambda>\lambda_0$ and $L\ge1$ as in Proposition~\ref{prop:comp}, there exists a countable family of pairwise disjoint balls $\{B_i\}$ with $20B_i\subset B_{\rho_2}$ such that
\begin{equation*}
 \Bigl|\bigl(B_{\rho_1}\cap\{\varphi(\cdot,|Du|)>8L^q\lambda\}\bigr)\setminus\bigcup_i 5B_i\Bigr|=0,
\end{equation*}
and for every $i$, it holds that
\begin{equation}\label{eq:ex-av}
  \fint_{B_i}\Bigl(\varphi(x,|Du|)+\frac{\varphi(x,|F|)}{\varepsilon\delta^2}\Bigr)\dx\ge 4\lambda,
  \qquad
  \fint_{20B_i}\Bigl(\varphi(x,|Du|)+\frac{\varphi(x,|F|)}{\varepsilon\delta^2}\Bigr)\dx<4\lambda.
\end{equation}

Let $E$ be the set of all Lebesgue points of $\varphi(\cdot,|Du|)$ in $B_{\rho_1}\cap\{\varphi(\cdot,|Du|)>8L^q\lambda\}$. By the Lebesgue differentiation theorem, we see that 
\begin{equation}\label{eq:leb}
  \bigl|(B_{\rho_1}\cap\{\varphi(\cdot,|Du|)>8L^q\lambda\})\setminus E\bigr|=0. 
\end{equation}
For each $y\in E$, we consider the set of radii
\begin{equation*}
 \mathbb{I}_y\coloneqq\biggl\{s\in(0,\rho_2-\rho_1] : \fint_{B_s(y)}\Bigl(\varphi(x,|Du|)+\frac{\varphi(x,|F|)}{\varepsilon\delta^2}\Bigr)\dx\ge4\lambda\biggr\}.
\end{equation*}
Since $y\in E$ is a Lebesgue point of $\varphi(\cdot,|Du|)$ and $L\ge1$, we have
\begin{equation*}
 \lim_{s\to0}\fint_{B_s(y)}\varphi(x,|Du|)\dx
 =\varphi\bigl(y,|Du(y)|\bigr)
 >8L^q\lambda
 \ge8\lambda
 >4\lambda,
\end{equation*}
then there exists a sufficiently small $s_0 \in(0,\rho_2-\rho_1]$ such that
\begin{equation*}
 \fint_{B_{s_0}(y)}\Bigl(\varphi(x,|Du|)+\frac{\varphi(x,|F|)}{\varepsilon\delta^2}\Bigr)\dx
 \ge\fint_{B_{s_0}(y)}\varphi(x,|Du|)\dx
>4\lambda,
\end{equation*}
which shows that $\mathbb{I}_y$ is nonempty. For every $s\in \mathbb{I}_y$, since $y\in B_{\rho_1}$ and $s\le\rho_2-\rho_1$, we see $B_s(y)\subset B_{\rho_2}\subset B_{2r}$. The definition of $\mathbb{I}_y$ and $\lambda_0$ imply that
\begin{equation*}
 \begin{aligned}[b]
  4\lambda
  \le{}&\fint_{B_s(y)}\Bigl(\varphi(x,|Du|)+\frac{\varphi(x,|F|)}{\varepsilon\delta^2}\Bigr)\dx\\
  \le{}&\Bigl(\frac{2r}{s}\Bigr)^n\fint_{B_{2r}}\Bigl(\varphi(x,|Du|)+\frac{\varphi(x,|F|)}{\varepsilon\delta^2}\Bigr)\dx
  =4\lambda_0\Bigl(\frac{\rho_2-\rho_1}{20s}\Bigr)^n.
 \end{aligned}
\end{equation*}
Since $\lambda>\lambda_0$, we obtain $20s<\rho_2-\rho_1$. Hence $20B_s(y)\subset B_{\rho_2}$ for every $s\in\mathbb{I}_y$. For each $y\in E$, the integral average in the definition of $\mathbb{I}_y$ depends continuously on $s>0$. Since $\mathbb{I}_y$ is nonempty and bounded above by $\frac{\rho_2-\rho_1}{20}$, it has a maximum, which we denote by $\bar{s}_y$. By maximality, $\bar{s}_y\in\mathbb{I}_y$ and $20\bar{s}_y\notin\mathbb{I}_y$, so that
\begin{equation*}
 \fint_{B_{\bar{s}_y}(y)}\Bigl(\varphi(x,|Du|)+\frac{\varphi(x,|F|)}{\varepsilon\delta^2}\Bigr)\dx\ge4\lambda,
 \qquad
 \fint_{20B_{\bar{s}_y}(y)}\Bigl(\varphi(x,|Du|)+\frac{\varphi(x,|F|)}{\varepsilon\delta^2}\Bigr)\dx<4\lambda.
\end{equation*}
Finally, the family $\bigl\{B_{\bar{s}_y}(y)\bigr\}_{y\in E}$ can cover $E$ and has uniformly bounded radii $\bar{s}_y<\frac{\rho_2-\rho_1}{20}$. The Vitali covering lemma implies that there exists a countable pairwise disjoint subfamily $\{B_i\} \subset \{B_{\bar{s}_y}(y)\}_{y\in E}$ such that $E\subset\bigcup_i 5B_i$. Recalling~\eqref{eq:leb}, we conclude that $\{B_i\}$ satisfies the desired properties.

\medskip
\noindent\textbf{Step 2. Superlevel-set estimate.}
In this step, we claim that for any $\lambda>\lambda_0$ as in Step~1, there exists a constant $c=c\,(n)>0$ such that
\begin{equation}\label{eq:lvl}
 \begin{aligned}[b]
  &\int_{B_{\rho_1}\cap\{\varphi(\cdot,|Du|)>8L^q\lambda\}}\varphi(x,|Du|)\dx\\
  \le{}&c\,\varepsilon\int_{B_{\rho_2}\cap\{\varphi(\cdot,|Du|)>\lambda\}}\varphi(x,|Du|)\dx
   +\frac{c}{\delta^2}\int_{B_{\rho_2}\cap\{\varphi(\cdot,|F|)>\varepsilon\delta^2\lambda\}}\varphi(x,|F|)\dx
 \end{aligned}
\end{equation}

To prove~\eqref{eq:lvl}, we will first show that for every $i$, it holds that
\begin{equation}\label{eq:ex-lo}
 \int_{5B_i\cap\{\varphi(\cdot,|Du|)>8L^q\lambda\}}\varphi(x,|Du|)\dx
 \le c\,\varepsilon\lambda\,|B_i|.
\end{equation}
We denote
\begin{equation}\label{eq:lam-i}
  \lambda_i\coloneqq\fint_{20B_i}\varphi(x,|Du|)\dx,
\end{equation}
and then $\lambda_i<4\lambda$ by~\eqref{eq:ex-av} and $\lambda_i\le\frac{\tau}{|20B_i|}$ by the energy bound condition in Theorem~\ref{thm:main}. 
If $\lambda_i\le4\varepsilon\lambda$, then $5B_i\subset20B_i$ and $\int_{20B_i}\varphi(x,|Du|)\dx\le4\varepsilon\lambda\,|20B_i|$ directly give~\eqref{eq:ex-lo}. Otherwise $\lambda_i>4\varepsilon\lambda$, then~\eqref{eq:ex-av} yields
\begin{equation}\label{eq:F-i}
 \fint_{20B_i}\varphi(x,|F|)\dx
 <4\varepsilon\delta^2\lambda
 <\delta^2\lambda_i.
\end{equation}
By~\eqref{eq:lam-i} and~\eqref{eq:F-i}, we may apply Proposition~\ref{prop:comp} on $20B_i$ with $\lambda=\lambda_i$ to obtain a comparison function $v_i$ satisfying
\begin{equation}\label{eq:vi}
 \|Dv_i\|_{L^\infty(5B_i)}\le L\,\varphi_{20B_i}^{-1}(\lambda_i)
 \quad\text{and}\quad
 \fint_{5B_i}\bigl|\varphi(x,|Du|)-\varphi_{20B_i}(|Dv_i|)\bigr|\dx\le\varepsilon\lambda_i.
\end{equation}
By the first inequality in ~\eqref{eq:vi} and \eqref{eq:d2}, we have
\begin{equation*}
 \varphi_{20B_i}(|Dv_i|)
 \le\varphi_{20B_i}\bigl(L\,\varphi_{20B_i}^{-1}(\lambda_i)\bigr)
 \le L^q\lambda_i
 <4L^q\lambda
 \qquad\text{a.e.\ in }5B_i.
\end{equation*}
Hence, for almost every $x\in 5B_i\cap\{\varphi(\cdot,|Du|)>8L^q\lambda\}$, we have
\begin{equation*}
 \begin{aligned}[b]
  \frac{1}{2}\varphi(x,|Du|)
  &<\varphi(x,|Du|)-4L^q\lambda\\
  &<\varphi(x,|Du|)-\varphi_{20B_i}(|Dv_i|)\\
  &\le\bigl|\varphi(x,|Du|)-\varphi_{20B_i}(|Dv_i|)\bigr|.
 \end{aligned}
\end{equation*}
Integrating and using the second inequality in~\eqref{eq:vi} yields
\begin{equation*}
 \begin{aligned}[b]
  &\int_{5B_i\cap\{\varphi(\cdot,|Du|)>8L^q\lambda\}}\varphi(x,|Du|)\dx\\
  \le{}&2\int_{5B_i}\bigl|\varphi(x,|Du|)-\varphi_{20B_i}(|Dv_i|)\bigr|\dx\\
  \le{}&2\varepsilon\lambda_i|5B_i|
  \le c\,\varepsilon\lambda\,|B_i|.
 \end{aligned}
\end{equation*}

By the first inequality in~\eqref{eq:ex-av}, we have
\begin{equation*}
 \begin{aligned}[b]
  4\lambda\,|B_i|
  \le{}&\int_{B_i}\varphi(x,|Du|)\dx
   +\frac{1}{\varepsilon\delta^2}\int_{B_i}\varphi(x,|F|)\dx\\
  ={}&\int_{B_i\cap\{\varphi(\cdot,|Du|)\le\lambda\}}\varphi(x,|Du|)\dx
   +\int_{B_i\cap\{\varphi(\cdot,|Du|)>\lambda\}}\varphi(x,|Du|)\dx\\
  &+\frac{1}{\varepsilon\delta^2}\int_{B_i\cap\{\varphi(\cdot,|F|)\le\varepsilon\delta^2\lambda\}}\varphi(x,|F|)\dx
   +\frac{1}{\varepsilon\delta^2}\int_{B_i\cap\{\varphi(\cdot,|F|)>\varepsilon\delta^2\lambda\}}\varphi(x,|F|)\dx\\
  \le{}&2\lambda\,|B_i|
   +\int_{B_i\cap\{\varphi(\cdot,|Du|)>\lambda\}}\varphi(x,|Du|)\dx
   +\frac{1}{\varepsilon\delta^2}\int_{B_i\cap\{\varphi(\cdot,|F|)>\varepsilon\delta^2\lambda\}}\varphi(x,|F|)\dx,
 \end{aligned}
\end{equation*}
and subtracting $2\lambda\,|B_i|$ from both sides yields
\begin{equation}\label{eq:Bi}
 2\lambda\,|B_i|
 \le\int_{B_i\cap\{\varphi(\cdot,|Du|)>\lambda\}}\varphi(x,|Du|)\dx
  +\frac{1}{\varepsilon\delta^2}\int_{B_i\cap\{\varphi(\cdot,|F|)>\varepsilon\delta^2\lambda\}}\varphi(x,|F|)\dx.
\end{equation}
Combining \eqref{eq:ex-lo} and \eqref{eq:Bi} we obtain
\begin{equation*}
 \begin{aligned}[b]
  &\int_{5B_i\cap\{\varphi(\cdot,|Du|)>8L^q\lambda\}}\varphi(x,|Du|)\dx\\
  \le{}&c\,\varepsilon\int_{B_i\cap\{\varphi(\cdot,|Du|)>\lambda\}}\varphi(x,|Du|)\dx
   +\frac{c}{\delta^2}\int_{B_i\cap\{\varphi(\cdot,|F|)>\varepsilon\delta^2\lambda\}}\varphi(x,|F|)\dx.
 \end{aligned}
\end{equation*}
Since the balls $5B_i$ cover $B_{\rho_1}\cap\{\varphi(\cdot,|Du|)>8L^q\lambda\}$ up to a null set and the $B_i$ are pairwise disjoint in $B_{\rho_2}$, summing over $i$ gives~\eqref{eq:lvl}.

\medskip
\noindent\textbf{Step 3. Proof of the $L^\gamma$ estimate.}
We first introduce the truncation operator
\begin{equation*}
\big[\varphi(\cdot,|Du|)\big]^\gamma_T\coloneqq
\varphi(x,|Du|)\min\bigl\{\varphi(x,|Du|),\,T\bigr\}^{\gamma-1}
\end{equation*}
for $\gamma>1$ and $T\in(0,\infty)$. By Fubini's theorem we obtain
\begin{equation*}
 \begin{aligned}[b]
  \int_{B_{\rho_1}}\bigl[\varphi(x,|Du|)\bigr]_T^\gamma\dx
  ={}&(\gamma-1)\int_{B_{\rho_1}}\varphi(x,|Du|)\biggl(\int_0^T t^{\gamma-2}\mathbf{1}_{\{\varphi(\cdot,|Du|)>t\}}(x)\,\dd t\biggr)\dx\\
  ={}&(\gamma-1)\int_0^T t^{\gamma-2}\biggl(\int_{B_{\rho_1}\cap\{\varphi(\cdot,|Du|)>t\}}\varphi(x,|Du|)\dx\biggr)\,\dd t\\
  ={}&(\gamma-1)\int_0^{\min\{T,\,8L^q\lambda_0\}}t^{\gamma-2}\biggl(\int_{B_{\rho_1}\cap\{\varphi(\cdot,|Du|)>t\}}\varphi(x,|Du|)\dx\biggr)\,\dd t\\
  &+(\gamma-1)\int_{8L^q\lambda_0}^{\max\{T,\,8L^q\lambda_0\}}t^{\gamma-2}\biggl(\int_{B_{\rho_1}\cap\{\varphi(\cdot,|Du|)>t\}}\varphi(x,|Du|)\dx\biggr)\,\dd t\\
  \eqqcolon{}&J_1+J_2.
 \end{aligned}
\end{equation*}
For $J_1$, since $B_{\rho_1}\subset B_{2r}$, we have
\begin{equation*}
 \begin{aligned}[b]
  J_1
  &\le(\gamma-1)\int_0^{8L^q\lambda_0}t^{\gamma-2}\,\dd t\int_{B_{2r}}\varphi(x,|Du|)\dx\\
  &=(8L^q\lambda_0)^{\gamma-1}\int_{B_{2r}}\varphi(x,|Du|)\dx.
 \end{aligned}
\end{equation*}
For $J_2$, if $T\le 8L^q\lambda_0$ then $J_2=0$; if $T>8L^q\lambda_0$, we change variables $t=8L^q\lambda$ (so $t^{\gamma-2}\,\dd t=(8L^q)^{\gamma-1}\lambda^{\gamma-2}\,\dd\lambda$ and $\lambda\in\bigl(\lambda_0,\frac{T}{8L^q}\bigr)$) and apply~\eqref{eq:lvl} to obtain
\begin{equation*}
 \begin{aligned}[b]
  J_2
  ={}&(8L^q)^{\gamma-1}(\gamma-1)\int_{\lambda_0}^{\frac{T}{8L^q}}\lambda^{\gamma-2}\biggl(\int_{B_{\rho_1}\cap\{\varphi(\cdot,|Du|)>8L^q\lambda\}}\varphi(x,|Du|)\dx\biggr)\,\dd\lambda\\
  \le{}&c\,\varepsilon\int_{\lambda_0}^{\frac{T}{8L^q}}\lambda^{\gamma-2}\biggl(\int_{B_{\rho_2}\cap\{\varphi(\cdot,|Du|)>\lambda\}}\varphi(x,|Du|)\dx\biggr)\,\dd\lambda\\
  &+\frac{c}{\delta^2}\int_{\lambda_0}^{\frac{T}{8L^q}}\lambda^{\gamma-2}\biggl(\int_{B_{\rho_2}\cap\{\varphi(\cdot,|F|)>\varepsilon\delta^2\lambda\}}\varphi(x,|F|)\dx\biggr)\,\dd\lambda,
 \end{aligned}
\end{equation*}
where $c=c\,(n,p,q,\gamma)>0$.
With the substitution $\mu=\varepsilon\delta^2\lambda$, we have $\lambda^{\gamma-2}\,\dd\lambda=(\varepsilon\delta^2)^{1-\gamma}\mu^{\gamma-2}\,\dd\mu$. Applying Fubini's theorem again, we obtain
\begin{equation*}
 \begin{aligned}[b]
  J_2
  \le{}&c\,\varepsilon\int_{0}^{T}\lambda^{\gamma-2}\biggl(\int_{B_{\rho_2}\cap\{\varphi(\cdot,|Du|)>\lambda\}}\varphi(x,|Du|)\dx\biggr)\,\dd\lambda\\
  &+\frac{c}{\varepsilon^{\gamma-1}\delta^{2\gamma}}\int_0^\infty\mu^{\gamma-2}\biggl(\int_{B_{2r}\cap\{\varphi(\cdot,|F|)>\mu\}}\varphi(x,|F|)\dx\biggr)\,\dd\mu\\
  ={}&c\,\varepsilon\int_{B_{\rho_2}}\bigl[\varphi(x,|Du|)\bigr]_T^\gamma\dx
   +\frac{c}{\varepsilon^{\gamma-1}\delta^{2\gamma}}\int_{B_{2r}}\varphi(x,|F|)^\gamma\dx.
 \end{aligned}
\end{equation*}
Combining the estimates for $J_1$ and $J_2$ gives
\begin{equation}\label{eq:tr-0}
 \begin{aligned}[b]
  \int_{B_{\rho_1}}\bigl[\varphi(x,|Du|)\bigr]_T^\gamma\dx
  \le{}&c\,\lambda_0^{\gamma-1}\int_{B_{2r}}\varphi(x,|Du|)\dx\\
  &+c_3\varepsilon\int_{B_{\rho_2}}\bigl[\varphi(x,|Du|)\bigr]_T^\gamma\dx
   +\frac{c}{\varepsilon^{\gamma-1}\delta^{2\gamma}}\int_{B_{2r}}\varphi(x,|F|)^\gamma\dx,
 \end{aligned}
\end{equation}
for $c_3=c_3\,(n,p,q,\gamma)>0$.
By the definition of $\lambda_0$ and Jensen's inequality, we have
\begin{equation}\label{eq:lam0}
 \begin{aligned}[b]
  &\lambda_0^{\gamma-1}\int_{B_{2r}}\varphi(x,|Du|)\dx\\
  ={}&\biggl(\frac{1}{4}\Bigl(\frac{40r}{\rho_2-\rho_1}\Bigr)^n\fint_{B_{2r}}\Bigl(\varphi(x,|Du|)+\frac{\varphi(x,|F|)}{\varepsilon\delta^2}\Bigr)\dx\biggr)^{\gamma-1}|B_{2r}|\fint_{B_{2r}}\varphi(x,|Du|)\dx\\
  \le{}&c\,\Bigl(\frac{r}{\rho_2-\rho_1}\Bigr)^{n(\gamma-1)}|B_{2r}|\biggl(\fint_{B_{2r}}\Bigl(\varphi(x,|Du|)+\frac{\varphi(x,|F|)}{\varepsilon\delta^2}\Bigr)\dx\biggr)^\gamma\\
  \le{}&c\,\Bigl(\frac{r}{\rho_2-\rho_1}\Bigr)^{n(\gamma-1)}\Biggl(|B_{2r}|\biggl(\fint_{B_{2r}}\varphi(x,|Du|)\dx\biggr)^\gamma+\frac{1}{\varepsilon^\gamma\delta^{2\gamma}}\int_{B_{2r}}\varphi(x,|F|)^\gamma\dx\Biggr).
 \end{aligned}
\end{equation}
We now choose $\varepsilon=\varepsilon(n,p,q,\gamma)\in(0,1)$ such that
\begin{equation}\label{eq:eps}
 c_3\varepsilon\le\frac{1}{2},
\end{equation}
which fixes $\delta=\delta_3(n,p,q,\varepsilon)\in\bigl(0,\frac{1}{2}\bigr)$. Putting~\eqref{eq:lam0} and~\eqref{eq:eps} into~\eqref{eq:tr-0} yields
\begin{equation}\label{eq:iter}
 \begin{aligned}[b]
  &\int_{B_{\rho_1}}\bigl[\varphi(x,|Du|)\bigr]_T^\gamma\dx\\
  \le{}&\frac{1}{2}\int_{B_{\rho_2}}\bigl[\varphi(x,|Du|)\bigr]_T^\gamma\dx\\
  &+c\,\Bigl(\frac{r}{\rho_2-\rho_1}\Bigr)^{n(\gamma-1)}\Biggl(|B_{2r}|\biggl(\fint_{B_{2r}}\varphi(x,|Du|)\dx\biggr)^\gamma+\int_{B_{2r}}\varphi(x,|F|)^\gamma\dx\Biggr)
 \end{aligned}
\end{equation}
for all $r\le\rho_1<\rho_2\le2r$. Since for each fixed $T>0$ we have
\begin{equation*}
 \sup_{r\le s\le2r}\int_{B_s}\bigl[\varphi(x,|Du|)\bigr]_T^\gamma\dx
 \le T^{\gamma-1}\int_{B_{2r}}\varphi(x,|Du|)\dx<\infty,
\end{equation*}
applying Lemma~\ref{lem:iter} to~\eqref{eq:iter} gives
\begin{equation*}
 \int_{B_r}\bigl[\varphi(x,|Du|)\bigr]_T^\gamma\dx
 \le c\,|B_{2r}|\biggl(\fint_{B_{2r}}\varphi(x,|Du|)\dx\biggr)^\gamma
  +c\int_{B_{2r}}\varphi(x,|F|)^\gamma\dx,
\end{equation*}
with $c=c\,(n,p,q,\gamma)>0$ independent of $T$. Letting $T\to\infty$ and applying the monotone convergence theorem, we obtain
\begin{equation*}
 \fint_{B_r}\varphi(x,|Du|)^\gamma\dx
 \le c\,\biggl(\fint_{B_{2r}}\varphi(x,|Du|)\dx\biggr)^\gamma
  +c\fint_{B_{2r}}\varphi(x,|F|)^\gamma\dx.
\end{equation*}
Finally, since $\varphi(\cdot,|Du|)\in L^1_{\mathrm{loc}}(\Omega)$, every $x_0\in\Omega$ admits an $r>0$ with $B_{2r}(x_0)\Subset\Omega$, $2r\le R$ and $\int_{B_{2r}(x_0)}\varphi(x,|Du|)\dx\le\tau$, so a standard covering argument via~\eqref{eq:cz} yields $\varphi(\cdot,|Du|)\in L^\gamma_{\mathrm{loc}}(\Omega)$.
\end{proof}

\printbibliography

\end{document}